%% file: main.tex
\documentclass{article}

\usepackage{graphicx} 
\usepackage[round]{natbib}
\usepackage[left=2cm,right=2cm]{geometry}
\usepackage{amssymb,amsfonts,amsmath,amsthm,bm}
\usepackage{thmtools}
\usepackage{bbm}
\usepackage{xcolor}
\usepackage{hyperref}
\usepackage{cleveref}

\usepackage{url}            
\usepackage{booktabs}       
\usepackage{nicefrac}       
\usepackage{microtype}      

\usepackage{graphicx}
\usepackage{enumitem}

\usepackage{xargs}

\input{macros}

\makeatletter
\@ifundefined{newcounteralias}{}{%
  \renewcommand\thmt@autorefsetup{\@xa\def\csname\thmt@envname autorefname\@xa\endcsname\@xa{\thmt@thmname}}%
}
\makeatother

\theoremstyle{plain}
\declaretheorem[numberwithin=section,style=plain]{theorem}
\declaretheorem[sibling=theorem]{proposition,lemma,corollary,example}
\declaretheorem[sibling=theorem,style=remark]{remark}
\declaretheorem[numberwithin=section,style=definition,sibling=theorem]{definition,assumption}

\crefname{assumption}{assumption}{assumptions}

\allowdisplaybreaks

\title{Gradient Descent Convergence and Second-Order Analysis of the Sliced-Wasserstein Distance}

\author{Christophe Vauthier}

\begin{document}

\maketitle

\begin{abstract}
    We provide a threefold contribution to the study of the optimization properties of the semi-discrete Sliced-Wasserstein (SW) distance. First, we prove convergence of the gradient descent of the SW distance, provided a certain condition on the target measure, covering discrete, radial and Gaussian measures, is met. Second, for arbitrary target measures, we show that the semi-discrete SW distance is continuously twice differentiable on the dense open set corresponding to point clouds with no three aligned points, and we derive an explicit expression for its Hessian. Third, we prove using the Hessian that local minima of the semi-discrete SW do not concentrate on one-dimensional sets and that their weak measure-theoretic limits present a finite 1-Riesz energy.
\end{abstract}

\section{Introduction}

Many statistical learning tasks, for instance in neural network training \citep{chizat2018global,mei2018mean} or generative modeling \citep{bond2021deep}, can be cast as the approximation of an intractable target probability measure $\rho \in \cP(\R^d)$, through the minimization of a functional of the form $\mu \in \cP(\R^d) \mapsto \cD(\mu|\rho)$, where $\cD$ is a discrepancy between probability measures. Such problems are often tackled in practice in their semi-discretized form, where we consider discrete uniform measures $\mu_X = \frac 1N \sum_{i=1}^N \delta_{X_i}$ supported on a set of particles $X \in (\R^d)^N$, and compute gradient descent (or more sophisticated first-order optimization algorithms) on the discretized functional $F : X \in (\R^d)^N \mapsto \cD(\mu_X|\rho)$.
\medbreak
Common choices of discrepancies $\cD$ are optimal-transport distances such as the \emph{Wasserstein distance} (of order 2) $\W_2$, defined for every pair of probability measures $\mu,\nu \in \cP_2(\R^d)$ with finite second order moment by
\begin{equation}
    \W_2(\mu,\nu)^2 := \min_{\gamma \in \Pi(\mu,\nu)} \int |x-y|^2 \dd\gamma(x,y)
\end{equation}
where $\Pi(\mu,\nu) := \{\gamma \in \cP(\R^d \times \R^d) \setcond \pi_{1\#}\gamma = \mu,\ \pi_{2\#}\gamma = \nu\}$ is the set of \emph{transport plans} between $\mu$ and $\nu$\footnote{We denote by $f_\#\mu$ the pushforward of a measure $\mu$ on a measurable space $X$ by a measurable function $f : X \to Y$, defined by $f_\#\mu(A) := \mu(f^{-1}(A))$.}. The Wasserstein distance is well-defined on discrete measures and offers a meaningful distance between probability measures that takes into account the geometry of their supports \citep{santambrogio2015optimal}. However, it suffers from two drawbacks, which are a large (superquadratic) computational cost \citep{peyre2019computational} and a curse of dimensionality which deteriorates its statistical efficiency exponentially in the dimension \citep{graf2007foundations}. As a consequence, several alternatives to the Wasserstein distance have been proposed to mitigate these issues, based on entropic regularization \citep{cuturi2013sinkhorn}, or on the favorable properties of one-dimensional transport. This is the case of the \emph{Sliced-Wasserstein distance} $\SW_2$ \citep{bonneel2015sliced}, which is defined for every $\mu,\nu \in \cP_2(\R^d)$ by
\begin{equation}
    \SW_2(\mu,\nu)^2 := \int_{\bS^{d-1}} \W_2^2(P_{\theta\#}\mu,P_{\theta\#}\nu) \dd \theta
\end{equation}
where $\dd\theta$ denotes the uniform distribution on the unit sphere $\bS^{d-1}$, and $P_\theta : \R^d \to \R$ is the projection $x \mapsto \sca{x}{\theta}$. It can be shown that $\SW_2$ is indeed a distance on $\cP_2(\R^d)$, and that it induces the same topology as $\W_2$ for compactly supported measures \citep{bonnotte2013unidimensional}. Moreover, since the one-dimensional Wasserstein distance can be efficiently computed in linearithmic time in the number of samples, the Sliced-Wasserstein distance can be efficiently estimated by Monte-Carlo approximation. As a consequence, it has been the focus of a growing interest in the machine learning literature, with applications for example to generative modeling \citep{kolouri2018sliced,liutkus2019sliced,du2023nonparametric} and variational inference \citep{yi2023sliced}.
\medbreak
While the statistical properties of the Sliced-Wasserstein distance have been the object of significant work in the literature \citep{nadjahi2020,nietert2022statistical}, its optimization properties remain poorly understood. This is in particular the case of those of the gradient descent of the semi-discretized Sliced-Wasserstein distance 
\begin{equation}
    F : X \in (\R^d)^N \mapsto \frac 12 \SW_2^2(\mu_X,\rho),
\end{equation}
with respect to a fixed target measure $\rho \in \cP_2(\R^d)$. First, while it is known that $F$ is $C^1$ outside of the generalized diagonal $\Delta_N := \{X \in (\R^d)^N \setcond \exists i \neq j, \ X_i = X_j\}$ and that the limit points of the gradient descent scheme 
\begin{equation} \label{eq:gd_scheme}
    X^{k+1} \leftarrow X^k - \lambda \nabla F(X^k)
\end{equation}
are critical points of $F$ \citep{vauthier2025towards}, it is not known whether or under what conditions the gradient descent converges to a critical point of $F$. Moreover, investigating the critical points of $F$ is complicated by the lack of understanding of the second-order regularity of $F$: while we know that it must be twice differentiable almost everywhere in virtue of being semi-concave \citep{vauthier2025towards}, we do not know the precise points at which $F$ is twice differentiable and we furthermore lack an explicit expression of its Hessian.
\medbreak
In contrast, existing work on the optimization of the Sliced-Wasserstein has tended to focus on variations or particular cases of this setting: for instance, \citet{tanguy2024discrete_sw_losses} study the optimization of the $\SW_2$ distance through Monte-Carlo estimators for a discrete target measure $\rho$, \citet{cozzi2025long} analyze the convergence of continuous-time gradient flows of the Sliced-Wasserstein when $\rho$ is a Gaussian measure, and \citet{bonnotte2013unidimensional} and \citet{li2025measuretransferstochasticslicing} consider a distinct optimization scheme from gradient descent, where the descent direction is instead obtained by slicing and matching over $L \leq d$ orthogonal directions.

\paragraph{Notations and conventions} We assume $d \geq 2$ throughout the article. For every $N > 0$, we denote $\frkS_N$ the group of permutations of $\{1,\ldots,N\}$. For every $k > 0$, we denote $\cL^k$ the Lebesgue measure on $\R^k$, and for every $\alpha > 0$, we denote $\cH^\alpha$ the (normalized) $\alpha$-dimensional Hausdorff measure. Given a point cloud $X \in (\R^d)^N$, we denote by $\mu_X$ the corresponding empirical measure $\mu_X := \frac 1N \sum_{i=1}^N \delta_{X_i}$. Given a measure $\mu \in \cP_2(\R^d)$ and a unit vector $\theta \in \bS^{d-1}$, we will often denote the projected measure $P_{\theta\#}\mu$ as simply $\mu_\theta$.

\paragraph{Main results} Our contributions in this work directly address these limitations of the existing literature. First, in \Cref{sec:convergence_gd}, we prove convergence to a critical point of the gradient descent \eqref{eq:gd_scheme} of the semi-discrete Sliced-Wasserstein (\Cref{th:sw_gd_converges}) for certain common classes of target measures $\rho$. More precisely, our results can be summarized by the following theorem (which is obtained as a combination of \Cref{th:sw_gd_converges}, \Cref{prop:measures_with_omin_condition} and \Cref{rk:gd_converges_to_limiting_critical_point}):

\begin{theorem} \label{th:sw_gd_convergence_summary} (Convergence of the gradient descent) 
    Assume that $\rho$ is discrete with finite support, radial, or a Gaussian measure. Then, for every step size $\lambda \in (0,Nd)$ and starting point $X^0 \in (\R^d)^N \setminus \Delta_N$, the sequence $(X^k)_k$ defined by $X^{k+1} = X^k - \lambda \nabla F(X^k)$ for every $k \geq 0$ converges towards a point $X \in (\R^d)^N$, which is a critical point of $F$ if $X \notin \Delta_N$ (and $0 \in \partial F(X)$ in general, where $\partial F$ denotes the limiting subdifferential of $F$).
\end{theorem}

To prove this result, we employ a strategy similar to that of \citet{portales2025sequential}, which uses o-minimality theory to prove the convergence of Lloyd's algorithm for the Wasserstein distance for target measures presenting an analytic density. We show that, when the target measure $\rho$ satisfies a certain assumption (\Cref{assumption:barycenters_omin_condition}) related to o-minimality theory (which is the case of the classes of measures mentioned in \Cref{th:sw_gd_convergence_summary}), then the function $F$ satisfies a Kurdyka-Lojasiewicz inequality, which can then be used to prove convergence of the gradient descent.

\medbreak

Second, in \Cref{sec:sw_hessian}, we show, \emph{without any assumption on the target measure $\rho$} (except from finite second-order moment), that the semi-discrete Sliced-Wasserstein loss $F$ is $C^2$ on a dense open subset of $(\R^d)^N$, and we moreover give an explicit expression for its Hessian. More precisely, let $\Omega \subseteq (\R^d)^N$ be the open set consisting of point clouds $X = (X_1,\ldots,X_N) \in (\R^d)^N \setminus \Delta_N$ such that there are not three distinct indices $i<j<k$ such that $X_i,X_j,X_k$ are aligned. Since two vectors $x,y \in \R^d$ are collinear iff $x_i y_j = x_j y_i$ for every $i,j \in \{1,\ldots,d\}$, it is clear that $\Omega$ is a dense open set. We then have the following result: 

\begin{restatable}{theorem}{swhessianthm} \label{th:sw_hessian}
    The function $F$ is $C^2$ on $\Omega$. Moreover, for every $X \in \Omega$, the Hessian $\nabla^2 F(X)$ is the symmetric matrix given for every $H \in (\R^d)^N$ by
    \begin{equation} \label{eq:sw_hessian}
        \sca{\nabla^2 F(X)H}{H} = \frac{1}{Nd} \|H\|^2 - \frac{C_d}{N} \sum_{i < j} \int_{\{\sca{X_i-X_j}{\theta} = 0\}} \frac{\sca{H_i-H_j}{\theta}^2(b_{\theta,k_{ij}(X,\theta)+1} - b_{\theta,k_{ij}(X,\theta)})}{\|X_i-X_j\|} \dd\cH^{d-2}(\theta)
    \end{equation}
    where $C_d = 1/\cH^{d-1}(\bS^{d-1})$, the barycenters $b_{\theta,i}$ are defined in \Cref{prop:sw2_diff}, and, for every $i,j,X,\theta$, $k_{ij}(X,\theta)$ denotes any index $k \in \{1,\ldots,N-1\}$ such that there exists a permutation $\sigma \in \frkS_N$ such that $\sca{X_{\sigma(1)}}{\theta} \leq \ldots \leq \sca{X_{\sigma(N)}}{\theta}$ and $\{\sigma(k),\sigma(k+1)\} = \{i,j\}$.
\end{restatable}

We moreover show, with a simple counterexample (\Cref{prop:sw_C2_counterexample}), that $F$ cannot in general be expected to be $C^2$ outside the set $\Omega$.

\medbreak

Finally, in \Cref{sec:local_minima}, we use our expression of the Hessian to investigate local minima of $F$. Assuming that the projections $\rho_\theta$ of $\rho$ are uniformly bounded densities, we prove several non-concentration results on the local minima of $F$ and their measure-theoretic weak limits. In particular, we show that:
\begin{itemize}
    \item If $\rho$ is compactly supported, then, for $N$ large enough, $F$ admits no local minimum consisting of aligned points (\Cref{th:sw_no_aligned_local_minima})
    \item If $\mu \in \cP(\R^d)$ is the weak limit of a sequence of measures $(\mu_{X^N})_N$ where, for every $N > 0$, $X^N \in (\R^d)^N$ is a local minimum of the semi-discrete loss with $N$ particles $X \in (\R^d)^N \mapsto \frac 12 \SW_2^2(\mu_X,\rho)$, then $\mu$ gives no mass to sets of finite $\cH^1$-measure: that is, for every $A \subseteq \R^d$ such that $\cH^1(A) < +\infty$, we have $\mu(A) = 0$ (\Cref{cor:limit_of_local_min_no_h1_mass}).
\end{itemize}

(Recall that if $(\mu_n)_n \subseteq \cP(\R^d)$ is a sequence of probability measures, it is said to converge weakly to $\mu \in \cP(\R^d)$, which we denote $\mu_n \rightharpoonup \mu$, if for every continuous and bounded function $\varphi \in C_b(\R^d)$, it holds $\int \varphi \dd\mu_n \xrightarrow[n \to +\infty]{} \int \varphi \dd\mu$.)

\section{Background and Preliminary Results} \label{sec:background}

Given a probability measure $\mu \in \cP(\R)$ on the real line, its \emph{cumulative distribution function} is defined as $F_\mu(t) := \mu((-\infty,t])$ for every $t \in \R$. The \emph{quantile function} is the pseudo-inverse of $F_\mu$, defined as
\begin{equation}
    F^{-1}_\mu(x) = \inf \{ t \in \R \setcond F_\mu(t) \geq x \}, \quad x \in (0,1).
\end{equation}

It is a well-known property of optimal transport in one dimension \citep[Proposition 2.17]{santambrogio2015optimal} that for every $\mu,\nu \in \cP_2(\R)$, the Wasserstein distance between them writes as the $L^2$ norm between their quantile functions:
\begin{equation}
    \W_2^2(\mu,\nu) = \int_0^1 |F_\mu^{-1}(x) - F_\nu^{-1}(x)|^2 \dd x.
\end{equation}
In particular, if $\mu = \mu_X$ for some $X \in \R^N$, letting $\sigma \in \frkS_N$ be such that $X_{\sigma(1)} \leq \ldots \leq X_{\sigma(N)}$, we have
\begin{equation} \label{eq:w2_1d_semidiscrete_explicit}
    \W_2^2(\mu_X,\nu) = \sum_{i=1}^N \int_{(i-1)/N}^{i/N} |X_{\sigma(i)} - F_\nu^{-1}(x)|^2 \dd x = \frac 1N \sum_{i=1}^N \int |X_{\sigma(i)} - x|^2 \dd \nu_i(x)
\end{equation}
where for every $i \in \{1,\ldots,N\}$, we have set $\nu_i := N F^{-1}_{\nu\#}\cL^1_{|[(i-1)/N,i/N]} \in \cP_2(\R)$. More generally, since for every permutation $\sigma \in \frkS_N$, the measure $\gamma_\sigma := \frac 1N \sum_{i=1}^N \delta_{X_{\sigma(i)}} \otimes \nu_i$ is a transport plan $\gamma_\sigma \in \Pi(\mu_X,\nu)$, we have that
\begin{equation} \label{eq:w2_1d_as_min_over_sigma}
    \W_2^2(\mu_X,\nu) = \min_{\sigma \in \frkS_N} \frac 1N \sum_{i=1}^N \int |X_{\sigma(i)} - x|^2 \dd \nu_i(x).
\end{equation}
\medbreak
Thanks to these considerations, we may express more explicitly the Sliced-Wasserstein distance between a point cloud and a target measure in dimension $d > 1$. Let $\rho \in \cP_2(\R^d)$ be a fixed target measure, and fix $X \in (\R^d)^N$ a point cloud. For every direction $\theta \in \bS^{d-1}$, let $\sigma_{X,\theta} \in \frkS_N$ be such that $\sca{X_{\sigma_{X,\theta}(1)}}{\theta} \leq \ldots \leq \sca{X_{\sigma_{X,\theta}(N)}}{\theta}$. Moreover, for every $i \in \{1,\ldots,N\}$, define $\rho_{\theta,i} := N F^{-1}_{\rho_\theta\#}\cL^1_{|[(i-1)/N,i/N]} \in \cP_2(\R)$. Then, we have
\begin{equation}
    \SW_2^2(\mu_X,\rho) = \frac 1N \int_{\bS^{d-1}} \sum_{i=1}^N \int |\sca{X_{\sigma_{X,\theta}(i)}}{\theta} - x|^2 \dd\rho_{\theta,i}(x) \dd\theta.
\end{equation}

It turns out that differentiating formally the above expression while holding the $\sigma_{X,\theta}$ fixed yields the gradient of the semi-discrete Sliced-Wasserstein distance:
\begin{proposition}{\citep[Proposition B.9]{vauthier2025towards}} \label{prop:sw2_diff}
    Let $\rho \in \cP_2(\R^d)$ be a fixed target measure. Then the function $F : X \in (\R^d)^N \mapsto \frac 12 \SW_2^2(\mu_X,\rho)$ is $C^1$ on $(\R^d)^N \setminus \Delta_N$, and for every $X \notin \Delta_N$, the components of the gradient of $F$ at $X$ are given by
    \begin{align}
        \nabla_{X_i} F(X) &= \frac 1N \int_{\bS^{d-1}} \int (\sca{X_i}{\theta} - x) \theta \dd \rho_{\theta,\sigma_{X,\theta}^{-1}(i)}(x) \dd\theta  \\
        &= \frac 1N \left( \frac 1d X_i - \int_{\bS^{d-1}} b_{\theta,\sigma_{X,\theta}^{-1}(i)} \theta \dd\theta \right)
    \end{align}
    where for every $\theta \in \bS^{d-1}$ and $i\in \{1,\ldots,N\}$, we have defined the barycenter $b_{\theta,i} := \int x \dd\rho_{\theta,i}(x)$.
\end{proposition}

We have moreover the following regularity result on the barycenters $b_{\theta,i}$:

\begin{proposition} \label{prop:barycenter_maps_lipschitz}
    The barycenter maps $b_i : \theta \in \bS^{d-1} \mapsto b_{\theta,i} \in \R$, $i = 1,\ldots,N$, are Lipschitz continuous.
\end{proposition}

\begin{proof}
    For every $\theta \in \bS^{d-1}$, we have $b_{\theta,i} = N\int_{(i-1)/N}^{i/N} F_{\rho_\theta}^{-1}(x) \dd x$. Therefore, for every $\theta,\theta' \in \bS^{d-1}$,
    \begin{align}
        |b_i(\theta)-b_i(\theta')| &\leq N\int_{(i-1)/N}^{i/N} |F_{\rho_\theta}^{-1}(x) - F_{\rho_{\theta'}}^{-1}(x)| \dd x \\
        &\leq \sqrt{N} \sqrt{\int_0^1 |F_{\rho_\theta}^{-1}(x) - F_{\rho_{\theta'}}^{-1}(x)|^2 \dd x } = \sqrt{N} \W_2(\rho_\theta,\rho_{\theta'}) \\
        &\leq \sqrt{N\int \sca{x}{\theta-\theta'}^2 \dd\rho(x)} \leq \|\theta-\theta'\| \sqrt{N\int \|x\|^2 \dd\rho(x)}.
    \end{align}
    where we used the fact that $(P_\theta,P_{\theta'})_\#\rho$ is a transport plan between $\rho_\theta$ and $\rho_{\theta'}$ in the third line.
\end{proof}

Note that the discussion above, as well as \Cref{prop:sw2_diff} and \Cref{prop:barycenter_maps_lipschitz}, hold for \emph{any} target measure $\rho \in \cP_2(\R^d)$. In particular, we do not require that $\rho$ be absolutely continuous, without atoms, or have any other regularity conditions (besides having finite second order moment).

\section{Convergence of Gradient Descent} \label{sec:convergence_gd}

In this section, we use tools from o-minimality theory to show that under certain conditions on the target measure $\rho$, the iterates of the gradient descent of the semi-discrete Sliced-Wasserstein functional $F : X \in (\R^d)^N \mapsto \frac 12 \SW_2^2(\mu_X, \rho)$ converge towards a critical point of $F$.

\begin{assumption} \label{assumption:barycenters_omin_condition}
    The barycenter functions $b_i : \theta \in \bS^{d-1} \mapsto b_{\theta,i} \in \R$, $i=1,\ldots,N$, are globally subanalytic (see \Cref{subsec:o_minimal} below).
\end{assumption}

Let $X^0 \in (\R^d)^N \setminus \Delta_N$ be a fixed starting point, $\lambda > 0$ a fixed step size, and define the iterates $(X^i)_i$ of the gradient descent of $F$ with step size $\lambda$ as $X^{i+1} := X^i - \lambda \nabla F(X^i)$ for every $i \geq 0$. Then we have the following theorem:

\begin{theorem} \label{th:sw_gd_converges}
    Assume that $\lambda \in (0,Nd)$ and $\rho$ satisfies \Cref{assumption:barycenters_omin_condition}. Then the iterates $(X^i)_i$ stay outside of $\Delta_N$ and converge towards a point $X \in (\R^d)^N$, which is a critical point of $F$ if $X \notin \Delta_N$.
\end{theorem}

\begin{remark}
    In general, one cannot exclude the possibility that the convergence point $X$ lies on the generalized diagonal $\Delta_N$. This can happen, for instance, when properly approximating the target $\rho$ requires a number of distinct particles lower than $N$. For example, when $\rho = \delta_0$, we have $F(X) = \frac{1}{2Nd} \|X\|^2$, so that the gradient descent converges to the origin.
\end{remark}

Moreover, the following proposition gives examples of measures satisfying \Cref{assumption:barycenters_omin_condition}:

\begin{proposition} \label{prop:measures_with_omin_condition}
    The probability measure $\rho \in \cP_2(\R^d)$ satisfies \Cref{assumption:barycenters_omin_condition} if:
    \begin{enumerate}
        \item \label{item:omin_cond:finite_support} It is discrete with finite support.
        \item \label{item:omin_cond:radial} It is radial.
        \item \label{item:omin_cond:affine_transform} It is of the form $\rho = T_\#\tilde{\rho}$ where $\tilde{\rho}$ satisfies \Cref{assumption:barycenters_omin_condition} and $T$ is an affine transform.
        \item \label{item:omin_cond:gaussian} It is a nondegenerate Gaussian measure.
    \end{enumerate}
\end{proposition}

The rest of this section is devoted to proving \Cref{th:sw_gd_converges} and \Cref{prop:measures_with_omin_condition}.

\subsection{Background on o-minimal structures} \label{subsec:o_minimal}

In this subsection, we recall basic notions from the theory of o-minimal structures. For a more extensive treatment of the topic, we refer to \citep{coste1999introduction} or \citep{vandendries1996geometric}.

\begin{definition}
    An \emph{o-minimal structure} is a family $\cS = (\cS_n)_{n \in \N}$ such that, for every $n \in \N$, $\cS_n$ is a family of subsets of $\R^n$, and which satisfies the following conditions:
    \begin{itemize}
        \item For every $n \in \N$, $\cS_n$ contains all algebraic subsets (i.e. sets of the form $\{x \in \R^n \setcond \forall f \in I,\ f(x) = 0\}$ where $I \subseteq \R[X_1,\ldots,X_n]$ is a set of polynomials).
        \item For every $n \in \N$, $\cS_n$ is a Boolean subalgebra of $\R^n$ (i.e. it is stable by complement and finite union and intersection).
        \item For every $n,m \in \N$, $A \in \cS_n$ and $B \in \cS_m$, $A \times B \in \cS_{n+m}$.
        \item For every $n,m \in \N$ with $m < n$, if $A \in \cS_n$ and $L : \R^n \to \R^m$ is a linear map, $L(A) \in \cS_m$.
        \item $\cS_1$ is exactly the set of finite unions of points and intervals of $\R$.
    \end{itemize}
    A set $A \subseteq \R^n$ is said to be \emph{definable} (in the structure $\cS$) if $A \in \cS_n$. A function is said to be \emph{definable} in $\cS$ if its graph or epigraph is definable.
\end{definition}

\begin{definition}
    A function $f : \R^n \to \R$ is said to be a \emph{restricted analytic function} if there exists an analytic function $F$ defined on an open set containing $[-1,1]^n$, such that $f = F$ on $[-1,1]^n$ and $f = 0$ otherwise.
\end{definition}

\begin{proposition}
    There exists a smallest o-minimal structure, denoted $\Ran$, which contains the graphs of all restricted analytic functions. \newline
    There exists a smallest o-minimal structure, denoted $\Ranexp$, which contains $\Ran$ and the graph of the exponential function.
\end{proposition}

A set definable in $\Ran$ is called \emph{globally subanalytic}, and likewise a function definable in $\Ran$ is also called globally subanalytic. One important feature of o-minimal structures, which makes them especially relevant in optimization theory, is that functions that are definable in an o-minimal structure satisfy a type of inequality, called the Kurdyka-Lojasiewicz inequality, which is useful for proving the convergence of various gradient descent schemes.

\begin{definition}{\citep[Definition 7]{attouch2008proximal}} \label{def:kl_property}
    Let $U \subseteq \R^n$ be an open set, and $x_0 \in U$. We say that a lower semicontinuous function $f : U \to \R$ has the \emph{(nonsmooth) Kurdyka-Lojasiewicz (KL) property} at $x_0$ if there exists $\eta > 0$, a neighborhood $x_0 \in V \subseteq U$ and a continuous positive concave function $\psi : [0,\eta) \to \R_+$ such that $\psi(0) = 0$, $\psi$ is $C^1$ in $(0,\eta)$ with $\psi'(t) > 0$ for every $t \in (0,\eta)$, and for every point $x \in V$ such that $f(x_0) < f(x) < f(x_0) + \eta$, the \emph{Kurdyka-Lojasiewicz} inequality holds:
    \begin{equation}
        \psi'(f(x) - f(x_0)) \dist(0,\partial f(x)) \geq 1.
    \end{equation}
    where $\partial f(x)$ denotes the limiting subdifferential of $f$ at $x$. If $f$ has the KL property at every $x_0 \in U$, we say that $f$ has the KL property on $U$.
\end{definition}

We recall that the \emph{Fréchet subdifferential} $\hat{\partial} f(x)$ of a lower semicontinuous function $f$ at $x \in \R^n$ is the set of vectors $x^* \in \R^n$ such that
\begin{equation}
    \liminf_{y \to x, y \neq x} \frac{1}{\|y-x\|} (f(y)-f(x)-\sca{x^*}{y-x}) \geq 0,
\end{equation}
(we set $\partial f(x) = \emptyset$ if $f$ is not defined at $x$) and the \emph{limiting subdifferential} $\partial f(x)$ of $f$ at $x \in \R^n$ is the set of vectors $x^* \in \R^n$ for which there exists sequences $(x_k)_k$ and $(x_k^*)_k$ in $\R^n$, such that $x^*_k \in \hat{\partial} f(x_k)$ for every $k$, and $x_k \to x$, $f(x_k) \to f(x)$ and $x_k^* \to x^*$. When $f$ is $C^1$ at $x$, then $\hat{\partial}f(x) = \partial f(x) = \{\nabla f(x)\}$.

\begin{theorem}{\citep[Theorem 14]{attouch2008proximal}} \label{th:definable_in_o_min_is_kl}
    If $f : \R^n \to \R$ is lower semicontinuous and definable in some o-minimal structure, then $f$ has the KL property on $\R^n$. 
\end{theorem}

We next describe a particular class of functions definable in $\Ranexp$, called the constructible functions:

\begin{definition} \label{def:constructible}
    Let $X \subseteq \R^n$ be a globally subanalytic set. We define the set of \emph{constructible functions} on $X$, and we denote $\cC(X)$, the algebra of $\R$-valued functions generated by the globally subanalytic functions on $X$ and by the functions of the form $x \in X \mapsto \log f(x)$, where $f : X \to (0,+\infty)$ is globally subanalytic.
\end{definition}

Thus, since the globally subanalytic functions form an algebra, if $f \in \cC(X)$, there are globally subanalytic functions $f_i : X \to \R$ and $f_{i,j} : X \to (0,+\infty)$ such that $f$ is of the form
\begin{equation}
    f(x) = \sum_{i=1}^k f_i(x) \prod_{j=1}^{k_i} \log f_{i,j}(x), \quad x \in X.
\end{equation}
Clearly, all globally subanalytic functions are constructible, and all constructible functions are definable in $\Ranexp$. The remarkable property of constructible functions is that they enjoy a property of stability by partial integration, as shown by the following theorem:

\begin{theorem}{(Stability under integration \citep[Theorem 1.3]{cluckers2011stability})} \label{th:constructible_stable_partial_int}
    If $X \subseteq \R^n$ is globally subanalytic, and $f \in \cC(X \times \R^m)$, then the parametrized integral $I_X(f) : X \to \R$ defined for every $x \in X$ by
    \begin{equation}
        I_X(f)(x) := \begin{cases}
            \int_{\R^m} f(x,y) \dd y & \hbox{ if $f(a,\cdot)$ is integrable for all $a \in X$} \\ 0 & \hbox{ else}
        \end{cases}
    \end{equation}
    is such that $I_X(f) \in \cC(X)$.
\end{theorem}

We have as a direct corollary of \Cref{th:constructible_stable_partial_int}:

\begin{corollary} \label{cor:constr_on_sphere_stable_partial_int}
    If $X \subseteq \R^m$ is globally subanalytic, and $f \in \cC(X \times \bS^{d-1})$ is such that $f(a,\cdot)$ is integrable (with respect to $\dd\theta$) for every $a \in X$, then the parametrized integral $\tilde{I}_X(f) : x \in X \mapsto \int_{\bS^{d-1}} f(x,\theta)\dd\theta$ is in $\cC(X)$.
\end{corollary}

\begin{proof}
    Let $g : X \times \R^d \to \R$ be the function defined by $g(x,y) := f(x,y/|y|)$ if $0 < |y| \leq 1$, and $g(x,y) = 0$ else. Then $g$ is in $\cC(X \times \R^d)$. Indeed, if $f$ is of the form
    \begin{equation}
        f(x,y) = \sum_{i=1}^k f_i(x,y) \prod_{j=1}^{k_i} \log f_{i,j}(x,y), \quad (x,y) \in X \times \bS^{d-1},
    \end{equation}
    with the $f_i : X \times \bS^{d-1} \to \R$ and $f_{i,j} : X \times \bS^{d-1} \to (0,+\infty)$ globally subanalytic, then $g$ is of the form
    \begin{equation}
        g(x,y) = \sum_{i=1}^k \tilde{f}_i(x,y) \prod_{j=1}^{k_i} \log \tilde{f}_{i,j}(x,y), \quad (x,y) \in X \times \R^d,
    \end{equation}
    where $\tilde{f}_i(x,y) := f_i(x,y/|y|)$ and $\tilde{f}_{i,j}(x,y) := f_{i,j}(x,y/|y|)$ if $0 < |y| \leq 1$, and $\tilde{f}_i(x,y) := 0$ and $\tilde{f}_{i,j}(x,y) := 1$ else. The $\tilde{f}_i$ and $\tilde{f}_{i,j}$ are clearly globally subanalytic, so that $g$ is constructible on $X \times \R^d$. Now, for every $a \in X$, we have
    \begin{align}
        \int_{\R^d} g(a,y) \dd y &= \int_0^1 r^{d-1} \int_{\bS^{d-1}} g(a,r\theta) \dd\cH^{d-1}(\theta) \dd r \\
        &= \int_0^1 r^{d-1} \cH^{d-1}(\bS^{d-1}) \int_{\bS^{d-1}} f(a,\theta) \dd\theta \dd r \\
        &= \frac 1d \cH^{d-1}(\bS^{d-1}) \int_{\bS^{d-1}} f(a,\theta) \dd\theta = c_d \tilde{I}_X(f)(a)
    \end{align}
    where $c_d = \frac 1d \cH^{d-1}(\bS^{d-1}) \neq 0$. Thus $g(a,\cdot)$ is integrable for every $a \in X$, and $I_X(g) = c_d \tilde{I}_X(f)$. Since, by \Cref{th:constructible_stable_partial_int}, $I_X(g) \in \cC(X)$, it follows that $\tilde{I}_X(f) \in \cC(X)$.
\end{proof}

\subsection{Proof of the results}

\begin{proposition} \label{prop:sw_is_definable}
    If $\rho$ satisfies \Cref{assumption:barycenters_omin_condition}, then $F$ is definable in $\Ranexp$.
\end{proposition}

\begin{proof}
    For every $X \in (\R^d)^N$, we have $F(X) = \frac 12 \int_{\bS^{d-1}} g(\theta,X) \dd\theta$, where $g : (\R^d)^N \times \bS^{d-1} \to \R$ is the function defined by $g(\theta,X) := \W_2^2(\mu_{P_\theta(X)}, \rho_\theta)$. For every $X \in (\R^d)^N$ and $\theta \in \bS^{d-1}$, we have using \eqref{eq:w2_1d_as_min_over_sigma} that
    \begin{align}
        g(X,\theta) &= \min_{\sigma \in \frkS_N} \frac 1N \sum_{i=1}^N \int |\sca{X_{\sigma(i)}}{\theta} - x|^2 \dd\rho_{\theta,i}(x) \\
        &= \min_{\sigma \in \frkS_N} \frac 1N \sum_{i=1}^N \int |\sca{X_{\sigma(i)}}{\theta} - b_i(\theta)|^2 + 2(\sca{X_{\sigma(i)}}{\theta} - b_i(\theta))(b_i(\theta) - x) + |b_i(\theta) - x|^2 \dd\rho_{\theta,i}(x) \\
        &= \min_{\sigma \in \frkS_N} \frac 1N \sum_{i=1}^N (\sca{X_{\sigma(i)}}{\theta} - b_i(\theta))^2 + \frac 1N \sum_{i=1}^N (b_i(\theta)-x)^2 \dd\rho_{\theta,i}(x) \\
        &= \left(\min_{\sigma \in \frkS_N} g_\sigma(X,\theta)\right) + C(\theta)
    \end{align}
    with $g_\sigma(X,\theta) := \frac 1N \sum_{i=1}^N (\sca{X_{\sigma(i)}}{\theta} - b_i(\theta))^2$ and $C(\theta) := \frac 1N \sum_{i=1}^N (b_i(\theta)-x)^2 \dd\rho_{\theta,i}(x)$. Therefore
    \begin{equation}
        F(X) = \frac 12 \int_{\bS^{d-1}} \tilde{g}(X,\theta) \dd\theta + C_0
    \end{equation}
    with $\tilde{g}(X,\theta) := \min_{\sigma \in \frkS_N} g_\sigma(X,\theta)$ and $C_0 := \frac 12 \int_{\bS^{d-1}} C(\theta) \dd\theta$. By assumption, the barycenter maps $b_i$ are globally subanalytic, so the maps $g_\sigma$ are globally subanalytic for every $\sigma \in \frkS_N$. Thus $\tilde{g}$ is globally subanalytic as a minimum of $N!$ globally subanalytic functions, and is thus also constructible. Then, by \Cref{cor:constr_on_sphere_stable_partial_int}, the map $X \mapsto \int_{\bS^{d-1}} \tilde{g}(X,\theta) \dd\theta$ is also constructible, so also definable in $\Ranexp$. Since $C_0$ is clearly definable in $\Ranexp$ as it is a constant function of $(\R^d)^N$, it follows that $F$ is definable in $\Ranexp$. This finishes the proof.
\end{proof}

\begin{proof}[Proof of \Cref{th:sw_gd_converges}]
    By \Cref{prop:sw_is_definable}, $F$ is definable in $\Ranexp$. Thus, by \Cref{th:definable_in_o_min_is_kl}, $F$ satisfies the nonsmooth KL property on $(\R^d)^N$. Since $\lambda \in (0,Nd)$, by \citep[Proposition B.9]{vauthier2025towards}, we have for every $i \geq 0$ that $X^i \notin \Delta_N$ and 
    \begin{equation} \label{eq:l_191_descent_ineq}
        F(X^{i+1}) - F(X^i) \leq -C_\lambda \|\nabla F(X^i)\|^2 \leq 0.
    \end{equation}
    with $C_\lambda := \lambda(1-\lambda/(2Nd)) > 0$. From this, it follows that the sequence $(F(X^i))_i$ is nonincreasing, and there exists $F_\infty \geq 0$ such that $F(X^i) \to F_\infty$. Then, for every $k > 0$, it holds
    \begin{equation}
        \sum_{i=0}^{k-1} \|\nabla F(X^i)\|^2 \leq \frac{1}{C_\lambda} (F(X^0) - F(X^k)) \xrightarrow[k \to +\infty]{} \frac{1}{C_\lambda} (F(X^0) - F_\infty),
    \end{equation}
    from which it follows that the series $\|\nabla F(X^i)\|^2$ converges. In particular, $\nabla F(X^i) \to 0$, and $\|X^i - X^{i+1}\| \to 0$. Now, since the barycenter maps $b_j$ are continuous (by \Cref{prop:barycenter_maps_lipschitz}), they are bounded, so that by \Cref{prop:sw2_diff} the sequence $\nabla F(X^i) - \frac{1}{Nd} X^i$ is also bounded. In particular, since $\nabla F(X^i) \to 0$, this implies that the sequence of iterates $(X^i)_i$ is bounded. Let thus $\bar{X} \in (\R^d)^N$ be an accumulation point of $(X^i)_i$. By continuity of $F$, we then have $F(\bar{X}) = F_\infty$. We want to show that $X^i \to \bar{X}$. \newline
    First, if there exists $i_0 \geq 0$ such that $F(X^{i_0}) = F(X^{i_0+1})$, then $0 = F(X^{i_0+1}) - F(X^{i_0}) \leq -C_\lambda \|\nabla F(X^{i_0})\|^2$ so $\nabla F(X^{i_0}) = 0$, and the iterates $(X^i)_i$ are stationary for $i \geq i_0$. In particular, $\bar{X} = X^{i_0}$ and the convergence is clear. \newline
    Thus, we may assume in the rest of this proof that $F(\bar{X}) < F(X^{i+1}) < F(X^i)$ and $\nabla F(X^i) \neq 0$ for every $i \geq 0$. Since $F$ has the nonsmooth KL property at $\bar{X}$, let $U \subseteq (\R^d)^N$ be a neighborhood of $\bar{X}$ and $\eta > 0$ and $\psi : [0,\eta) \to \R_+$ be as in \Cref{def:kl_property}. Then, for every $i > 0$ such that $X^i \in U$ and $F(\bar{X}) < F(X^i) < F(\bar{X}) + \eta$, we have
    \begin{align}
        \psi(F(X^i)-F(\bar{X})) - \psi(F(X^{i+1})-F(\bar{X})) &\geq \psi'(F(X^i)-F(\bar{X})) (F(X^i) - F(X^{i+1})) \\
        &\geq \frac{1}{\|\nabla F(X^i)\|} (F(X^i) - F(X^{i+1})) \\
        &\geq C_\lambda \|\nabla F(X^i)\| = \frac{C_\lambda}{\lambda}\|X^{i+1}-X^i\| \label{eq:l_204_diff_iterates_bound}
    \end{align}
    where we used the concavity of $\psi$ in the first line, the KL property in the second line, and \eqref{eq:l_191_descent_ineq} in the third line. Let now $\veps > 0$ be fixed such that $B(\bar{X},\veps) \subseteq U$, and let $i_0 \geq 0$ be such that $\|X^{i_0} - \bar{X}\| < \frac{\veps}{2}$, $F(X^{i_0}) < F(\bar{X}) + \eta$ and $\frac{\lambda}{C_\lambda} \psi(F(X^{i_0})-F(\bar{X})) < \frac{\veps}{2}$ (note indeed that by continuity of $\psi$, $\psi(F(X^i)-F(\bar{X})) \to \psi(0) = 0$). Then we have $X^i \in B(\bar{X},\veps)$ for every $i \geq i_0$. Indeed, assume the contrary: then there exists a minimal $k > 0$ such that $X^{i+k} \notin B(\bar{X},\veps)$. Then we have using \eqref{eq:l_204_diff_iterates_bound} that
    \begin{align}
        \|X^{i_0} - X^{i_0+k}\| &\leq \sum_{j=1}^{k} \|X^{i_0+j-1}-X^{i_0+j}\| \\
        &\leq \frac{\lambda}{C_\lambda} (\psi(F(X^{i_0})-F(\bar{X})) - \psi(F(X^{i_0+k})-F(\bar{X}))) \\
        &\leq \frac{\lambda}{C_\lambda} \psi(F(X^{i_0})-F(\bar{X})) < \frac{\veps}{2}
    \end{align}
    so that $\|X^{i_0+k}-\bar{X}\| \leq \|X^{i_0+k}-X^{i_0}\| + \|X^{i_0}-\bar{X}\| < \veps$. But this contradicts the definition of $k$. Therefore, $\|X^i - \bar{X}\| \leq \veps$ for every $i \geq i_0$, and we have thus shown that $X^i \to \bar{X}$. If $\bar{X} \notin \Delta_N$, then $F$ is $C^1$ at $\bar{X}$, so that $\nabla F(\bar{X}) = \lim_{i \to +\infty} \nabla F(X^i) = 0$.
\end{proof}

\begin{remark} \label{rk:gd_converges_to_limiting_critical_point}
    In the case where the iterates $(X^i)_i$ converge to $X \in \Delta_N$, since we have shown that $\nabla F(X^i) \to 0$, and $F(X^i) \to F(X)$ by continuity of $F$, then $0 \in \partial F(X)$. The convergence point $X$ of the gradient descent is thus what is called a \emph{limiting-critical point} of $F$.
\end{remark}

\begin{proof}[Proof of \Cref{prop:measures_with_omin_condition}]
    If $\rho$ is radial, then the barycenter maps $b_i : \bS^{d-1} \to \R$ are constant, so they are clearly globally subanalytic. This proves point \ref{item:omin_cond:radial} of the proposition. In particular, since the standard Gaussian is radial, it satisfies \Cref{assumption:barycenters_omin_condition}. If $\rho = T_\#\tilde{\rho}$ where $\tilde{\rho}$ satisfies \Cref{assumption:barycenters_omin_condition}, and $T$ is an affine map defined by $T : x \in \R^d \mapsto Ax + b$ with $A \in \R^{d \times d}$ and $b \in \R^d$, then for every $\theta \in \bS^{d-1}$, we have
    \begin{equation}
        \rho_\theta = P_{\theta\#}T_\#\tilde{\rho} = (x \mapsto \sca{\theta}{Ax} + \sca{\theta}{b})_\#\tilde{\rho} = (x \mapsto \sca{A^T\theta}{x} + \sca{\theta}{b})_\#\tilde{\rho} = \tau_{\sca{\theta}{b}}\tilde{\rho}_{(A^T\theta)}
    \end{equation}
    where $\tau_v$ denotes the translation by $v \in \R$. In particular, the barycenter maps $b_i$ of $\rho$ are given in terms of the barycenter maps $\tilde{b}_i$ of $\tilde{\rho}$ by
    \begin{equation}
        b_i(\theta) = \begin{cases}
            \|A^T\theta\| \tilde{b}_i(A^T\theta/\|A^T\theta\|) + \sca{b}{\theta} & \hbox{ if } A^T\theta \neq 0 \\
            \sca{b}{\theta} & \hbox{ if }A^T\theta = 0
        \end{cases}, \quad \theta \in \bS^{d-1}, i \in \{1,\ldots,N\}.
    \end{equation}
    Since the $\tilde{b}_i$ are globally subanalytic by assumption, so are the $b_i$, and $\rho$ satisfies \Cref{assumption:barycenters_omin_condition}. This proves point \ref{item:omin_cond:affine_transform}. In particular, since every nondegenerate Gaussian measure is obtained as the pushforward by an affine transform of the standard Gaussian, which is radial, points \ref{item:omin_cond:radial} and \ref{item:omin_cond:affine_transform} together imply point \ref{item:omin_cond:gaussian}. \newline
    It remains to prove point \ref{item:omin_cond:finite_support}. Let $\rho = \sum_{m=1}^M \alpha_m \delta_{Y_m}$, with $Y_1,\ldots,Y_M \in \R^d$ distinct and $\alpha_1,\ldots,\alpha_M > 0$ such that $\sum_{m=1}^M \alpha_m = 1$. Then, the hyperplanes $\{X \setcond \sca{Y_i-Y_j}{X} = 0\}$ separate the sphere $\bS^{d-1}$ into at most $M!$ globally subanalytic cells $(\cC_\sigma)_{\sigma \in \frkS_M}$, where for every $\sigma \in \frkS_M$, $\cC_\sigma$ is the cell of the $\theta \in \bS^{d-1}$ such that $\sca{Y_{\sigma(1)}}{\theta} \leq \ldots \leq \sca{Y_{\sigma(M)}}{\theta}$. But one can then check that in every cell $\cC_\sigma$, there is a fixed family of coefficients $(c^\sigma_{i,m})_{i\in \{1,\ldots,N\}, m \in \{1,\ldots,M\}}$ such that
    \begin{equation}
        b_i(\theta) = \sum_{m=1}^M c^\sigma_{i,m} \sca{Y_m}{\theta}
    \end{equation}
    for every $\theta \in \cC_\sigma$ and $i\in\{1,\ldots,N\}$. Thus the barycenter maps $b_i$ are definable in $\Ran$ on every cell $\cC_\sigma$, and thus they are globally subanalytic.
\end{proof}

\section{Hessian of the Sliced-Wasserstein} \label{sec:sw_hessian}

In this section we investigate the $C^2$ regularity of the semi-discrete Sliced-Wasserstein loss $F : X \in (\R^d)^N \mapsto \frac 12 \SW_2^2(\mu_X,\rho)$, where $\rho \in \cP_2(\R^d)$ is any fixed target measure. Our main goal is to prove \Cref{th:sw_hessian}, which we restate below. Recall that $\Omega \subseteq (\R^d)^N$ is the open subset of point clouds with no three aligned points.

\swhessianthm*

\begin{remark} \label{rk:sw_hessian_well_defined}
    Note that the expression \eqref{eq:sw_hessian} is well-defined whenever $X \in \Omega$. Indeed, consider the equivalence relation $\sim$ on pairs $i<j$ such that $(i,j) \sim (k,l)$ iff $X_i - X_j$ and $X_k - X_l$ are collinear, and for every $i<j$ define the equator $S_{ij} = \{\theta \in \bS^{d-1} \setcond \sca{X_i-X_j}{\theta} = 0\}$. Then $S_{ij} = S_{kl}$ if $(i,j) \sim (k,l)$, and otherwise $S_{ij} \cap S_{kl}$ is a $\cH^{d-2}$-null set. Now, if we fix a pair $i<j$, the set $N_{ij} = \bigcup_{(k,l) \not\sim (i,j)} S_{kl} \cap S_{ij}$ is $\cH^{d-2}$-null by what precedes. Then, if $\theta \in S_{ij} \setminus N_{ij}$, we have $\sca{X_i}{\theta} = \sca{X_j}{\theta} =: u \in \R$, but there is no other index $k \neq i,j$ such that $\sca{X_k}{\theta} = u$ (indeed, otherwise we would have $\theta \in S_{ik} \cap S_{ij}$, which, since $\theta \notin N_{ij}$, would imply $(i,j) \sim (i,k)$, so that $X_i,X_j,X_k$ would be aligned, contradicting $X \in \Omega$). In particular, if we set $k := 1+\#\{l \setcond \sca{X_l}{\theta} < u\}$, then we see that for any permutation $\sigma \in \frkS_N$ such that $\sca{X_{\sigma(1)}}{\theta} \leq \ldots \leq \sca{X_{\sigma(N)}}{\theta}$, we have $\{\sigma(k),\sigma(k+1)\} = \{i,j\}$, so that $k_{ij}(X,\theta)$ is uniquely defined and equal to $k$. Thus, for every pair $i<j$, $k_{ij}(X,\cdot)$ is uniquely defined $\cH^{d-2}$-a.e. on $S_{ij}$, so that \eqref{eq:sw_hessian} is well-defined.
\end{remark}

\begin{remark}
    In the case $d = 2$, we have $C_2 = 1/(2\pi)$, and \eqref{eq:sw_hessian} rewrites by symmetry as
    \begin{equation} \label{eq:sw_hessian_2d}
        \sca{\nabla^2 F(X)H}{H} = \frac{1}{2N}\|H\|^2 - \frac{1}{\pi N} \sum_{i < j} \frac{\sca{H_i-H_j}{\theta_{ij}}^2}{\|X_i-X_j\|}(b_{\theta_{ij},k_{ij}+1} - b_{\theta_{ij},k_{ij}})
    \end{equation}
    with $k_{ij} := k_{ij}(X,\theta_{ij})$, and where $\theta_{ij} \in \bS^1$ is any one of the two unit vectors which is orthogonal to $X_i-X_j$. 
\end{remark}

\begin{remark}
    In general, $F$ cannot be expected to be $C^2$ in $(\R^d)^N \setminus \Delta_N$, as shown by \Cref{prop:sw_C2_counterexample}. On the other hand, for an example of target measure $\rho$ for which $F$ is $C^2$ in the whole $(\R^d)^N \setminus \Delta_N$, see \Cref{rk:sw_sliced_uniform_is_C2}.
\end{remark}

The rest of this section is devoted to the proof of \Cref{th:sw_hessian}. We fix a point cloud $X \in (\R^d)^N \setminus \Delta_N$ and a perturbation $H \in (\R^d)^N$ (for now, we don't assume that $X \in \Omega$). For every $t \in \R$, let $X^t := X + tH$ and define $f(t) := F(X^t)$. Then, for every $t \in \R$, we have
\begin{equation}
    f(t) = \frac 12 \SW_2^2(\mu_{X^t}, \rho) = \int_{\bS^{d-1}} g_\theta(t) \dd \theta,
\end{equation}
where, for every $\theta \in \bS^{d-1}$, we have defined $g_\theta(t) := \frac 12 \W_2^2(\mu_{P_\theta(X^t)}, \rho_\theta)$. Now, by the properties of 1D optimal transport (and in particular using \eqref{eq:w2_1d_as_min_over_sigma}), $g_\theta$ can be written as the minimum
\begin{equation} \label{eq:g_theta}
    g_\theta(t) = \min_{\sigma \in \frkS_N} g_{\theta,\sigma}(t),
\end{equation}
where for every permutation $\sigma \in \frkS_N$, $g_{\theta,\sigma}$ is the function given by
\begin{align}
    g_{\theta,\sigma}(t) &:= \frac{1}{2N} \sum_{i=1}^N \int |\sca{X_i^t}{\theta} - x|^2 \dd\rho_{\theta,\sigma^{-1}(i)}(x) \\
    &= \frac{1}{2N} \sum_{i=1}^N (\sca{X_i^t}{\theta} - b_{\theta,\sigma^{-1}(i)})^2 + C_\theta,
\end{align}
where $C_\theta$ is a quantity that does not depend on $t$ and $\sigma$, given by
\begin{equation}
    C_\theta = \frac{1}{2N} \sum_{i=1}^N \int (x - b_{\theta,i})^2 \dd\rho_{\theta,i}(x).
\end{equation}
Moreover, the minimum in \eqref{eq:g_theta} is attained for those $\sigma \in \frkS_N$ that order the projected point cloud $P_\theta(X^t)$. The functions $g_{\theta,\sigma}$ are clearly smooth, and their first and second derivatives are given by
\begin{align}
    g'_{\theta,\sigma}(t) &= \frac 1N \sum_{i=1}^N (\sca{X_i^t}{\theta} - b_{\theta,\sigma^{-1}(i)})\sca{\theta}{H_i} \label{eq:g_theta_sigma_der} \\
    g''_{\theta,\sigma}(t) &= \frac 1N \sum_{i=1}^N \sca{H_i}{\theta}^2 \label{eq:g_theta_sigma_second_der}.
\end{align}
Moreover, we know, using the fact that $F$ is $C^1$ outside the generalized diagonal, and the expression of its gradient (\Cref{prop:sw2_diff}), that $f$ is $C^1$ on the open set $\{t \in \R \setcond X^t \notin \Delta_N\}$, with derivative given by 
\begin{equation} \label{eq:sw_derivative_line}
    f'(t) = \int_{\bS^{d-1}} g'_{\theta,\sigma_{X^t,\theta}}(t) \dd\theta
\end{equation}
where $\sigma_{X^t,\theta}$ is any permutation ordering the point cloud $P_\theta(X^t)$.
\medbreak
Now, for every $(\theta,t) \in \bS^{d-1} \times \R$, define the set $S_{\theta,t} := \{\sigma \in \frkS_N \setcond \sca{X_{\sigma(1)}}{\theta} \leq \ldots \leq \sca{X_{\sigma(N)}}{\theta}\}$, and for every $\sigma \in \frkS_N$, let $S_\sigma := \{(\theta,t) \in \bS^{d-1} \times \R \setcond \sigma \in S_{\theta,t}\}$. We will first establish some results about these sets. 

\begin{lemma} \label{lemma:s_theta_t_singleton}
    Let $(\theta,t) \in \bS^{d-1} \times \R$ and $\sigma \in \frkS_N$. Then $S_{\theta,t}$ is the singleton $\{\sigma\}$ if and only if the condition $\sca{X^t_{\sigma(1)}}{\theta} < \ldots < \sca{X^t_{\sigma(N)}}{\theta}$ holds.
\end{lemma}

\begin{proof}
    This is clear from the definition of $S_{\theta,t}$.
\end{proof}

\begin{lemma}
    Let $\sigma \in \frkS_N$, then $S_\sigma$ is closed (in $\bS^{d-1} \times \R$), its interior is $\Int(S_\sigma) = \{(\theta,t) \setcond S_{\theta,t} = \{\sigma\}\}$ and its boundary is $\partial(S_\sigma) = \{(\theta,t) \setcond S_{\theta,t} \supsetneq \{\sigma\}\}$.
\end{lemma}

\begin{proof}
    Since $S_\sigma$ is defined as the set of the $(\theta,t) \in \bS^{d-1} \times \R$ satisfying $\sigma \in S_{\theta,t} \Leftrightarrow \sca{X^t_{\sigma(1)}}{\theta} \leq \ldots \leq \sca{X^t_{\sigma(N)}}{\theta}$, it is clear that $S_\sigma$ is closed. Define now $S'_\sigma$ to be the set of $(\theta,t)$ such that $\sca{X^t_{\sigma(1)}}{\theta} < \ldots < \sca{X^t_{\sigma(N)}}{\theta}$. Clearly, $S'_\sigma$ is open (in $\bS^{d-1} \times \R$), and $S'_\sigma \subseteq S_\sigma$, so that $S'_\sigma \subseteq \Int(S_\sigma)$. We want to prove that this inclusion is in fact an equality. Let $(\theta,t) \in S_\sigma \setminus S'_\sigma$ be fixed, we want to show that $(\theta,t) \in \partial S_\sigma$. Since $(\theta,t) \in S_\sigma$, we have $\sca{X_{\sigma(i)}^t}{\theta} \leq \sca{X_{\sigma(i+1)}^t}{\theta}$ for every $i=1,\ldots,N-1$, but since $(\theta,t) \notin S'_\sigma$, there exists $i \in \{1,\ldots,N-1\}$ such that $\sca{X_{\sigma(i)}^t}{\theta} = \sca{X_{\sigma(i+1)}^t}{\theta}$. Let $s \in \R$ and $n \in \R^d$, and let $t_\veps := t + \veps s$ and $\theta_\veps := (\theta+\veps n)/\|\theta+\veps n\|$ for every $\veps > 0$. To prove that $(\theta,t) \in \partial S_\sigma$, we need to find $s,n$ such that $(t_\veps,\theta_\veps) \notin S_\sigma$ for $\veps > 0$ small enough. Define 
    \begin{align}
        d_\veps &:= \sca{X_{\sigma(i+1)}^{t_\veps} - X_{\sigma(i)}^{t_\veps}}{\theta_\veps} \\
        &= \frac{1}{\|\theta+ \veps n\|} (\veps \sca{X_{\sigma(i+1)}^t - X_{\sigma(i)}^t}{n} + \veps s \sca{H_{\sigma(i+1)} - H_{\sigma(i)}}{\theta} + \veps^2 s \sca{H_{\sigma(i+1)} - H_{\sigma(i)}}{n}),
    \end{align}
    we then want $d_\veps < 0$ for $\veps > 0$ small enough. We choose $s$ and $n$ the following way:
    \begin{itemize}
        \item If $X_{\sigma(i+1)}^t \neq X_{\sigma(i)}^t$: take $s = 0$ and $n = -(X_{\sigma(i+1)}^t - X_{\sigma(i)}^t)$.
        \item Otherwise, since $X \notin \Delta_N$, we have $X_{\sigma(i+1)} \neq X_{\sigma(i)}$, so that $H_{\sigma(i+1)} \neq H_{\sigma(i)}$. We thus have $\|\theta+\veps n\|d_\veps = \veps s \sca{H_{\sigma(i+1)} - H_{\sigma(i)}}{\theta} + \veps^2 s \sca{H_{\sigma(i+1)} - H_{\sigma(i)}}{n}$.
        \begin{itemize}
            \item If $\sca{H_{\sigma(i+1)}-H_{\sigma(i)}}{\theta} \neq 0$, take $n = 0$ and $s = -\sgn(\sca{H_{\sigma(i+1)}-H_{\sigma(i)}}{\theta})$.
            \item Otherwise, take $s = -1$ and $n = H_{\sigma(i+1)}-H_{\sigma(i)}$.
        \end{itemize}
    \end{itemize}
    This proves that $(\theta,t) \in \partial S_\sigma$, and thus that $\Int(S_\sigma) = S'_\sigma$. Combined with \Cref{lemma:s_theta_t_singleton}, this finishes the proof.
\end{proof}

\begin{lemma}
    Let $\sigma \in \frkS_N$ and $\theta \in \bS^{d-1}$, then the fiber $(S_\sigma)_\theta := \{t \in \R \setcond (\theta,t) \in S_\sigma\}$ is a possibly empty closed interval, defined by the condition $\sca{X_{\sigma(1)}^t}{\theta} \leq \ldots \leq \sca{X_{\sigma(N)}^t}{\theta}$.
\end{lemma}

\begin{proof}
    It is clear from the definition of $S_\sigma$ that the fiber is defined by this condition, and it is straightforward to see that it defines a closed interval.
\end{proof}

For every $\sigma \in \frkS_N$ and $\theta \in \pi_{\bS^{d-1}}(S_\sigma)$, let $t_\sigma^l(\theta) \in [-\infty,+\infty)$ and $t_\sigma^r(\theta) \in (-\infty,+\infty]$ be respectively the lower bound and the upper bound of the interval $(S_\sigma)_\theta$. Define moreover the sets $S_\sigma^r := \{\theta \in \pi_{\bS^{d-1}}(S_\sigma) \setcond t_\sigma^r(\theta) < +\infty\}$ and $S_\sigma^l := \{\theta \in \pi_{\bS^{d-1}}(S_\sigma) \setcond t_\sigma^l(\theta) > -\infty\}$.

\begin{lemma} \label{lemma:s_sigma_are_partition}
    Let $\sigma,\tau \in \frkS_N$. If $\sigma \neq \tau$, then $\cH^{d-1} \times \cL^1(S_\sigma \cap S_\tau) = 0$.
\end{lemma}

\begin{proof}
    If $(\theta,t) \in S_\sigma \cap S_\tau$, then $\sigma$ and $\tau$ both order the point cloud $P_\theta(X^t)$, so that $\sca{X_{\sigma(i)}^t - X_{\tau(i)}^t}{\theta} = 0$ for every $i=1,\ldots,N$. Fix $i$ such that $\sigma(i) \neq \tau(i)$, we thus have
    \begin{equation}
        S_\sigma \cap S_\tau \subseteq \{(\theta,t) \setcond \sca{X_{\sigma(i)}^t - X_{\tau(i)}^t}{\theta} = 0\} = \{(\theta,t) \setcond \sca{A+tB}{\theta} = 0\}
    \end{equation}
    with $A = X_{\sigma(i)} - X_{\tau(i)} \neq 0$ (since $X \notin \Delta_N$) and $B = H_{\sigma(i)} - H_{\tau(i)}$. Thus
    \begin{equation}
        \cH^{d-1} \times \cL^1(S_\sigma \cap S_\tau) \leq \cH^{d-1} \times \cL^1(\{(\theta,t) \setcond \sca{A+tB}{\theta} = 0\}) = \int_{-\infty}^{+\infty} \cH^{d-1}(\{\theta \setcond \sca{A+tB}{\theta} = 0\}) \dd t.
    \end{equation}
    But since $A \neq 0$, we have $A+tB \neq 0$ for $\cL^1$-a.e. $t$, so that $\cH^{d-1}(\{\theta \setcond \sca{A+tB}{\theta} = 0\}) = 0$ for $\cL^1$-a.e. $t$. Thus $\cH^{d-1} \times \cL^1(S_\sigma \cap S_\tau) = 0$.
\end{proof}

We introduce now several sets and functions that will help characterize with more precision the behavior of the sets $S_\sigma^l,S_\sigma^r$ and the functions $t_\sigma^l,t_\sigma^r$. Fix $\sigma \in \frkS_N$ and $i \in \{1,\ldots,N-1\}$, and define the sets of directions
\begin{align}
    H_{\sigma,i,+1} &:= \{\theta \in \bS^{d-1} \setcond \sca{H_{\sigma(i+1)}}{\theta} < \sca{H_{\sigma(i)}}{\theta}\} \\
    H_{\sigma,i,0} &:= \{\theta \in \bS^{d-1} \setcond \sca{H_{\sigma(i+1)}}{\theta} = \sca{H_{\sigma(i)}}{\theta}\} \\
    H_{\sigma,i,-1} &:= \{\theta \in \bS^{d-1} \setcond \sca{H_{\sigma(i+1)}}{\theta} > \sca{H_{\sigma(i)}}{\theta}\},
\end{align}
and define the function $t_{\sigma,i} : \bS^{d-1} \setminus H_{\sigma,i,0} \to \R$ by
\begin{equation}
    t_{\sigma,i}(\theta) := -\frac{\sca{X_{\sigma(i+1)} - X_{\sigma(i)}}{\theta}}{\sca{H_{\sigma(i+1)} - H_{\sigma(i)}}{\theta}}, \quad \theta \notin H_{\sigma,i,0},
\end{equation}
that is, for every $\theta \notin H_{\sigma,i,0}$, $t_{\sigma,i}(\theta)$ is the unique $t \in \R$ such that $\sca{X^t_{\sigma(i)}}{\theta} = \sca{X^t_{\sigma(i+1)}}{\theta}$. The sets $H_{\sigma,i,\pm 1}$ are open, and the set $H_{\sigma,i,0}$ is open (and equal to $\bS^{d-1}$) if and only if $H_{\sigma(i)} = H_{\sigma(i+1)}$, and otherwise it is closed and an equator. It is moreover clear that the function $t_{\sigma,i}$ is continuous and even smooth on its domain of definition. For every vector $\bm{\eps} \in \{-1,0,+1\}^{N-1}$, define furthermore
\begin{equation}
    H_{\sigma,\bm{\eps}} := \bigcap_{i=1}^{N-1} H_{\sigma,i,\eps_i}
\end{equation}
so that the $H_{\sigma,\bm{\eps}}$, $\bm{\eps} \in \{-1,0,+1\}^{N-1}$ form a partition of $\bS^{d-1}$. We have the following proposition:

\begin{lemma}
    Let $\bm{\eps} \in \{-1,0,+1\}^{N-1}$, $\theta \in H_{\sigma,\bm{\eps}}$ and $t \in \R$. Then $t \in (S_\sigma)_\theta$ if and only if for every $i \in \{1,\ldots,N-1\}$:
    \begin{itemize}
        \item If $\eps_i = +1$, then $t \leq t_{\sigma,i}(\theta)$.
        \item If $\eps_i = -1$, then $t \geq t_{\sigma,i}(\theta)$.
        \item If $\eps_i = 0$, then $\sca{X_{\sigma(i)}}{\theta} \leq \sca{X_{\sigma(i+1)}}{\theta}$.
    \end{itemize}
\end{lemma}

\begin{proof}
    By definition of $S_\sigma$, $t \in (S_\sigma)_\theta$ if and only if
    \begin{equation}
        \sca{X_{\sigma(1)}^t}{\theta} \leq \ldots \leq \sca{X_{\sigma(N)}^t}{\theta}
    \end{equation}
    holds. However, by definition of the $t_{\sigma,i}$, we have:
    \begin{itemize}
        \item If $\eps_i = +1$, then $\theta \in H_{\sigma,i,+1}$, so that $\sca{H_{\sigma(i)}}{\theta} > \sca{H_{\sigma(i+1)}}{\theta}$. Therefore, $\sca{X^t_{\sigma(i)}}{\theta} \leq \sca{X^t_{\sigma(i+1)}}{\theta}$ holds if and only if $t \leq t_{\sigma,i}(\theta)$.
        \item Similarly, if $\eps_i = -1$, then $\sca{X^t_{\sigma(i)}}{\theta} \leq \sca{X^t_{\sigma(i+1)}}{\theta}$ if and only if $t \geq t_{\sigma,i}(\theta)$.
    \end{itemize}
    Moreover, if $\eps_i = 0$, then $\sca{H_{\sigma(i)}}{\theta} = \sca{H_{\sigma(i+1)}}{\theta}$, so that $\sca{X^t_{\sigma(i+1)}}{\theta} - \sca{X^t_{\sigma(i)}}{\theta} = \sca{X_{\sigma(i+1)}}{\theta} - \sca{X_{\sigma(i)}}{\theta}$ so one of the terms is nonnegative if and only if the other one is. This finishes the proof.
\end{proof}

This lemma has the following assertions as immediate consequences:

\begin{lemma} \label{lemma:expression_tr_tl}
    Let $\sigma \in \frkS_N$ and $\bm{\eps} \in \{-1,0,+1\}^{N-1}$ be fixed. Then, for every $\theta \in H_{\sigma,\bm{\eps}}$, $(S_\sigma)_\theta \neq \emptyset$ if and only if
    \begin{equation}
        \max_{i,\eps_i = -1} t_{\sigma,i}(\theta) \leq \min_{i,\eps_i = +1} t_{\sigma,i}(\theta)
    \end{equation}
    and for every $i$ such that $\eps_i = 0$, $\sca{X_{\sigma(i)}}{\theta} \leq \sca{X_{\sigma(i+1)}}{\theta}$\footnote{Here we use the conventions $\max \emptyset = -\infty$ and $\min \emptyset = +\infty$.}. In particular, $\pi_{\bS^{d-1}}(S_\sigma)$ is Borel. Moreover, 
    \begin{align}
        S_\sigma^r &= \pi_{\bS^{d-1}}(S_\sigma) \cap \bigcup_{\substack{\bm{\eps} \\ \exists i, \eps_i = +1}} H_{\sigma,\bm{\eps}} = \pi_{\bS^{d-1}}(S_\sigma) \cap \bigcup_{i=1}^{N-1} H_{\sigma,i,+1} \\
        S_\sigma^l &= \pi_{\bS^{d-1}}(S_\sigma) \cap \bigcup_{\substack{\bm{\eps} \\ \exists i, \eps_i = -1}} H_{\sigma,\bm{\eps}} = \pi_{\bS^{d-1}}(S_\sigma) \cap \bigcup_{i=1}^{N-1} H_{\sigma,i,-1}
    \end{align}
    so that $S_\sigma^r$ and $S_\sigma^l$ are open subsets of $\pi_{\bS^{d-1}}(S_\sigma)$, and the maps $t_\sigma^l$ and $t_\sigma^r$ are given by
    \begin{align}
        t_\sigma^r(\theta) &= \min_{i,\eps_i = +1} t_{\sigma,i}(\theta), \quad \theta \in S_\sigma^r \cap H_{\sigma,\bm{\eps}} \label{eq:tr_sigma} \\
        t_\sigma^l(\theta) &= \max_{i,\eps_i = -1} t_{\sigma,i}(\theta), \quad \theta \in S_\sigma^l \cap H_{\sigma,\bm{\eps}}. \label{eq:tl_sigma}
    \end{align}
\end{lemma}

In the following, we will extend $t_\sigma^r$ and $t_\sigma^l$ to $\bS^{d-1}$ using the expressions \eqref{eq:tr_sigma} and \eqref{eq:tl_sigma}. The map $t_\sigma^r$ will then be continuous and locally Lipschitz on every $H_{\sigma,\bm{\eps}}$ such that $\eps_i = +1$ for some $i$, and likewise for the map $t_\sigma^l$.
\medbreak
From now on, we fix $T > 0$ such that $X^t \notin \Delta_N$ for every $t \in [-T,T]$. We then prove the following proposition, which will be the first important step towards proving \Cref{th:sw_hessian}.

\begin{proposition} \label{prop:sw_weak_second_derivative_line}
    The function $f$ is weakly twice differentiable on $(-T,T)$, with weak second derivative $h$ given for every $t \in (-T,T)$ by
    \begin{equation}
        h(t) := \frac{1}{Nd} \|H\|^2 - \frac{1}{\cH^{d-1}(\bS^{d-1})} \sum_{\sigma \in \frkS_N} \left[ \int_{S_\sigma^r \cap \{t_\sigma^r = t\}} \frac{g'_{\theta,\sigma}(t)}{\|\nabla t_\sigma^r(\theta)\|} \dd\cH^{d-2}(\theta) - \int_{S_\sigma^l \cap \{t_\sigma^l = t\}} \frac{g'_{\theta,\sigma}(t)}{\|\nabla t_\sigma^l(\theta)\|} \dd\cH^{d-2}(\theta) \right],
    \end{equation}
    in the sense that for every test function $\varphi \in C_c^\infty(-T,T)$, it holds
    \begin{equation}
        \int_{-T}^T f(t)\varphi''(t) \dd t = \int_{-T}^T h(t) \varphi(t) \dd t.
    \end{equation}
\end{proposition}

\begin{proof}
    Fix $\varphi \in C_c^\infty(-T,T)$ a smooth test function. Since $X^t \notin \Delta_N$ for every $t \in (-T,T)$, we know that $f$ is $C^1$ on $(-T,T)$, so that by a simple integration by parts
    \begin{equation}
        \int_{-T}^T f(t) \varphi''(t) \dd t = - \int_{-T}^T f'(t) \varphi'(t) \dd t.
    \end{equation}
    Using \eqref{eq:sw_derivative_line}, we can write this integral as 
    \begin{equation}
        \int_{-T}^T f(t) \varphi''(t) \dd t = - \int_{-\infty}^{+\infty} \int_{\bS^{d-1}} g'_{\theta,\sigma_{X^t,\theta}}(t) \varphi'(t) \dd\theta \dd t,
    \end{equation}
    where $\sigma_{X^t,\theta}$ is any permutation ordering $P_\theta(X^t)$, that is, any element of $S_{\theta,t}$. Thus, using \Cref{lemma:s_sigma_are_partition}, we can write this integral as a sum of $N!$ integrals over the $S_\sigma$: denoting $C_d := 1/\cH^{d-1}(\bS^{d-1})$ so that $\dd\theta = C_d \dd\cH^{d-1}_{|\bS^{d-1}}(\theta)$, we have
    \begin{align}
        \int_{-T}^{T} f(t)\varphi''(t) \dd t &= -C_d \sum_{\sigma \in \frkS_N} \iint_{S_\sigma} g_{\theta,\sigma}'(t)\varphi'(t) \dd\cH^{d-1}(\theta) \dd t \\
        &= -C_d \sum_{\sigma \in \frkS_N} \int_{\pi_{\bS^{d-1}}(S_\sigma)} \int_{t_\sigma^l(\theta)}^{t_\sigma^r(\theta)} g_{\theta,\sigma}'(t)\varphi'(t) \dd t \dd\cH^{d-1}(\theta) \\
        &= C_d \sum_{\sigma \in \frkS_N} \int_{\pi_{\bS^{d-1}}(S_\sigma)} \int_{t_\sigma^l(\theta)}^{t_\sigma^r(\theta)} g_{\theta,\sigma}''(t)\varphi(t) \dd t \dd\cH^{d-1}(\theta) \\
        &\quad - C_d \sum_{\sigma \in \frkS_N} \int_{S_\sigma^r} g_{\theta,\sigma}'(t_\sigma^r(\theta)) \varphi(t_\sigma^r(\theta)) \dd\cH^{d-1}(\theta) \\
        &\quad + C_d \sum_{\sigma \in \frkS_N} \int_{S_\sigma^l} g_{\theta,\sigma}'(t_\sigma^l(\theta)) \varphi(t_\sigma^l(\theta)) \dd\cH^{d-1}(\theta) \\
        &=: C_d \left(\sum_{\sigma \in \frkS_N} A_\sigma - \sum_{\sigma \in \frkS_N} B_\sigma + \sum_{\sigma \in \frkS_N} C_\sigma \right) \label{eq:l_228_integral_decomp_abc_sigma}
    \end{align}
    where we used an integration by parts to obtain the third equality, using the fact that the $g''_{\theta,\sigma}$ are smooth. The sum of the $A_\sigma$ is easy to compute: indeed, we have
    \begin{align}
        C_d \sum_{\sigma \in \frkS_N} A_\sigma &= C_d \sum_{\sigma \in \frkS_N} \int_{\pi_{\bS^{d-1}}(S_\sigma)} \int_{t_\sigma^l(\theta)}^{t_\sigma^r(\theta)} g_{\theta,\sigma}''(t)\varphi(t) \dd t \dd\cH^{d-1}(\theta) \\
         &= C_d \sum_{\sigma \in \frkS_N} \iint_{S_\sigma} g_{\theta,\sigma}''(t)\varphi(t) \dd\cH^{d-1}(\theta) \dd t \\
        &= C_d \sum_{\sigma \in \frkS_N} \iint_{S_\sigma} \frac 1N \sum_{i=1}^N \sca{H_i}{\theta}^2 \varphi(t) \dd\cH^{d-1}(\theta) \dd t \\
        &= \int_{-\infty}^{+\infty} \int_{\bS^{d-1}} \frac 1N \sum_{i=1}^N \sca{H_i}{\theta}^2 \varphi(t) \dd\theta \dd t \\
        &= \int_{-\infty}^{+\infty} \frac{1}{Nd} \|H\|^2 \varphi(t) \dd t \label{eq:l_236_sum_of_a_sigma}
    \end{align}
    where we used \eqref{eq:g_theta_sigma_second_der} in the third line, and again \Cref{lemma:s_sigma_are_partition} in the fourth line. We now turn our attention to the terms $B_\sigma$ and $C_\sigma$. Fix $\sigma \in \frkS_N$, then we have
    \begin{equation}
        B_\sigma = \int_{S_\sigma^r} g'_{\theta,\sigma}(t_\sigma^r(\theta)) \varphi(t_\sigma^r(\theta)) \dd\cH^{d-1}(\theta).
    \end{equation}
    We want to apply the coarea formula to rewrite this expression into a double integral over $\R$ and the level sets of $t_\sigma^r$. Observe first that 
    \begin{equation} \label{eq:l_243_b_sigma_expr}
        B_\sigma = \sum_{\substack{\bm{\eps} \in \{-1,0,+1\}^{N-1} \\ H_{\sigma,\bm{\eps}} \hbox{ open}}} \int_{S_\sigma^r \cap \{|t_\sigma^r| \leq T\} \cap H_{\sigma,\bm{\eps}}} g'_{\theta,\sigma}(t_\sigma^r(\theta)) \varphi(t_\sigma^r(\theta)) \dd\cH^{d-1}(\theta). 
    \end{equation}
    Indeed, $\varphi$ is compactly supported in $(-T,T)$, and if $H_{\sigma,\bm{\eps}}$ is not open, then it has null $\cH^{d-1}$-measure as it is contained in some equator $H_{\sigma,i,0}$. Let thus $\bm{\eps}$ be such that $H_{\sigma,\bm{\eps}}$ is open. By \Cref{lemma:expression_tr_tl}, the function $t_\sigma^r$ is given for $\theta \in H_{\sigma,\bm{\eps}}$ by $t_\sigma^r(\theta) = \min_{i,\eps_i = +1} t_{\sigma,i}(\theta)$, so that it is continuous and locally Lipschitz on $H_{\sigma,\bm{\eps}}$, and thus $\cH^{d-1}$-almost everywhere differentiable. Moreover, since $t_\sigma^r$ is the minimum of the $t_{\sigma,i}$ for $\eps_i = +1$, $t_\sigma^r$ is differentiable at $\theta \in H_{\sigma,\bm{\eps}}$ if and only if the set $\{\nabla t_{\sigma,i}(\theta) \setcond i, \eps_i = +1 \hbox{ and } t_{\sigma,i}(\theta) = t_\sigma^r(\theta) \}$ is a singleton $\{v\}$, in which case $\nabla t_\sigma^r(\theta) = v$. Now, for every $i$ and $\theta \notin H_{\sigma,i,0}$, the (Riemannian) gradient of $t_{\sigma,i}$ at $\theta$ is given by
    \begin{equation} \label{eq:t_sigma_i_gradient}
        \nabla t_{\sigma,i}(\theta) = - \frac{\sca{\Delta_{\sigma,i}H}{\theta}\Delta_{\sigma,i}X - \sca{\Delta_{\sigma,i}X}{\theta}\Delta_{\sigma,i}H}{\sca{\Delta_{\sigma,i}H}{\theta}^2} = -\frac{\Delta_{\sigma,i}X^{t_{\sigma,i}(\theta)}}{\sca{\Delta_{\sigma,i}H}{\theta}}
    \end{equation}
    where for brevity we have noted $\Delta_{\sigma,i}X := X_{\sigma(i+1)} - X_{\sigma(i)}$ (and similarly for $\Delta_{\sigma,i}H$). Thus, if $\theta \in H_{\sigma,\bm{\eps}}$ is a critical point of $t_\sigma^r$, that is $\nabla t_\sigma^r(\theta) = 0$, then there exists $i$ such that $\eps_i = +1$, $t_{\sigma,i}(\theta) = t_\sigma^r(\theta)$ and $\nabla t_{\sigma,i}(\theta) = 0$. However, by \eqref{eq:t_sigma_i_gradient}, this means $\Delta_{\sigma,i}X^{t_\sigma^r(\theta)} = 0$, and in particular $X^{t_\sigma^r(\theta)} \in \Delta_N$. But by definition of $T$, this implies that $|t_\sigma^r(\theta)| > T$. Therefore, $t_\sigma^r$ has no critical point in $H_{\sigma,\bm{\eps}} \cap \{|t_\sigma^r| \leq T\}$. We can thus apply the coarea formula to \eqref{eq:l_243_b_sigma_expr}, and we obtain
    \begin{equation} \label{eq:l_255_b_sigma_after_coarea}
        B_\sigma = \sum_{\substack{\bm{\eps} \in \{-1,0,+1\}^{N-1} \\ H_{\sigma,\bm{\eps}} \hbox{ open}}} \int_{-T}^T \int_{S_\sigma^r \cap H_{\sigma,\bm{\eps}} \cap \{t_\sigma^r = t\}} \frac{g'_{\theta,\sigma}(t) \varphi(t)}{\|\nabla t_\sigma^r(\theta)\|} \dd\cH^{d-2}(\theta) \dd t. 
    \end{equation}
    Now, if $H_{\sigma,\bm{\eps}}$ is not open, it is contained in some equator $H_{\sigma,i,0}$, so that we have $\cH^{d-2}(H_{\sigma,\bm{\eps}}) < +\infty$, and it follows that the set $H_{\sigma,\bm{\eps}} \cap \{t_\sigma^r = t\}$ has null $\cH^{d-2}$-measure for almost every $t \in \R$. Therefore, we may sum in \eqref{eq:l_255_b_sigma_after_coarea} over all the $H_{\sigma,\bm{\eps}}$, and we have 
    \begin{equation} \label{eq:l_259_b_sigma_final}
        B_\sigma = \int_{-T}^T \int_{S_\sigma^r \cap \{t_\sigma^r = t\}} \frac{g'_{\theta,\sigma}(t) \varphi(t)}{\|\nabla t_\sigma^r(\theta)\|} \dd\cH^{d-2}(\theta) \dd t. 
    \end{equation}
    Similarly, we show that 
    \begin{equation} \label{eq:l_263_c_sigma_final}
        C_\sigma = \int_{-T}^T \int_{S_\sigma^r \cap \{t_\sigma^l = t\}} \frac{g'_{\theta,\sigma}(t) \varphi(t)}{\|\nabla t_\sigma^l(\theta)\|} \dd\cH^{d-2}(\theta) \dd t. 
    \end{equation}
    Combining \eqref{eq:l_228_integral_decomp_abc_sigma}, \eqref{eq:l_236_sum_of_a_sigma}, \eqref{eq:l_259_b_sigma_final} and \eqref{eq:l_263_c_sigma_final}, we thus obtain
    \begin{equation}
        \int_{-T}^T f(t) \varphi''(t) \dd t = \int_{-T}^T h(t) \varphi(t) \dd t
    \end{equation}
    with
    \begin{equation}
        h(t) = \frac{1}{Nd} \|H\|^2 - C_d \sum_{\sigma \in \frkS_N} \left[\int_{S_\sigma^r \cap \{t_\sigma^r = t\}} \frac{g'_{\theta,\sigma}(t)}{\|\nabla t_\sigma^r(\theta)\|} \dd\cH^{d-2}(\theta) - \int_{S_\sigma^l \cap \{t_\sigma^l = t\}} \frac{g'_{\theta,\sigma}(t)}{\|\nabla t_\sigma^l(\theta)\|} \dd\cH^{d-2}(\theta) \right].
    \end{equation}
    This finishes the proof.
\end{proof}

In the following, we denote by $\Omega' \subseteq (\R^d)^N$ the open set consisting of the $X \in (\R^d)^N \setminus \Delta_N$ such that the differences $X_i - X_j$ are pairwise non-collinear ; that is, for every two distinct pairs $(i,j) \neq (k,l)$ of indices with $i < j$ and $k < l$, $X_i - X_j$ and $X_k - X_l$ are not collinear. Again, it is clear that $\Omega'$ is a dense open set, with $\Omega' \subseteq \Omega$. In the next lemma, we prove that, in the case where $X \in \Omega'$, the weak second derivative given in \Cref{prop:sw_weak_second_derivative_line} can actually be expressed in terms of the Hessian given in \Cref{th:sw_hessian}:

\begin{lemma} \label{lemma:weak_second_derivative_given_by_hessian}
    Assume that $T > 0$ is such that $X^t \in \Omega'$ for every $t \in (-T,T)$. Then the weak second derivative $h$ in \Cref{prop:sw_weak_second_derivative_line} is given for every $t \in (-T,T)$ by $h(t) = \Phi(X^t,H)$, where $\Phi : \Omega \times (\R^d)^N \to \R$ is given by
    \begin{equation} \label{eq:def_phi_hessian}
        \Phi(X,H) := \frac{1}{Nd} \|H\|^2 - \frac{C_d}{N} \sum_{i < j} \int_{\{\sca{X_i-X_j}{\theta} = 0\}} \frac{\sca{H_i-H_j}{\theta}^2(b_{\theta,k_{ij}(X,\theta)+1} - b_{\theta,k_{ij}(X,\theta)})}{\|X_i-X_j\|} \dd\cH^{d-2}(\theta)
    \end{equation}
    for every $X \in \Omega$ and $H \in (\R^d)^N$, where $C_d$ and the $k_{ij}$ are the same as in \Cref{th:sw_hessian}\footnote{Note that $\Phi$, just like \eqref{eq:sw_hessian}, is well-defined on $\Omega \times (\R^d)^N$ and not just $\Omega' \times (\R^d)^N$ !}.
\end{lemma}

\begin{proof}
    For every pair $1 \leq i < j \leq N$ and every $t \in \R$, let $S^t_{i,j} \subseteq \bS^{d-1}$ be the equator $\{\sca{X_i^t - X_j^t}{\theta} = 0\}$. \newline
    Let $t \in (-T,T)$ and $\theta \in \bS^{d-1}$. If there exists $\sigma \in \frkS_N$ such that $\theta \in S_\sigma^r \cap \{t_\sigma^r = t\}$, then, since $t = t_\sigma^r(\theta)$, we have $(\theta,t) \in \partial S_\sigma$, so that there exists $k$ such that $\sca{X_{\sigma(k+1)}^t - X_{\sigma(k)}^t}{\theta} = 0$, and $\theta \in S_{\sigma(k),\sigma(k+1)}^t$. From this, we see that for every $t \in (-T,T)$,
    \begin{equation} \label{eq:l_286_h_expression}
        h(t) = \frac{1}{Nd}\|H\|^2 - C_d \sum_{i < j} \int_{S_{i,j}^t} \sum_{\substack{\sigma \in \frkS_N \\ t_\sigma^r(\theta) = t}} \frac{g'_{\theta,\sigma}(t)}{\|\nabla t_\sigma^r(\theta)\|} - \sum_{\substack{\sigma \in \frkS_N \\ t_\sigma^l(\theta) = t}} \frac{g'_{\theta,\sigma}(t)}{\|\nabla t_\sigma^l(\theta)\|} \dd\cH^{d-2}(\theta).
    \end{equation}
    We used here the fact that, since $X^t \in \Omega'$, the equators $S_{i,j}^t$, $i < j$, are pairwise disjoint up to a $\cH^{d-2}$-null set. Fix now $t \in (-T,T)$, a pair $i < j$ and an element $\theta \in S^t_{i,j}$, such that $\theta$ is not in any other equator $S^t_{k,l}$ for $k<l$ and $\{k,l\} \neq \{i,j\}$ (since $X^t \in \Omega'$, this is the case of $\cH^{d-2}$-almost every $\theta \in S_{i,j}^t$). Then, there exists a permutation $\sigma \in \frkS_N$ and an index $k \in \{1,\ldots,N-1\}$ such that $\sigma(k) = i$, $\sigma(k+1) = j$ and 
    \begin{equation} \label{eq:l_290_ordering_one_coincidence}
        \sca{X_{\sigma(1)}^t}{\theta} < \ldots < \sca{X_{\sigma(k)}^t}{\theta} = \sca{X_{\sigma(k+1)}^t}{\theta} < \ldots < \sca{X_{\sigma(N)}^t}{\theta}.
    \end{equation}
    Define moreover $\tau \in \frkS_N$ by $\tau(k) = j$, $\tau(k+1) = i$ and $\tau(l) = \sigma(l)$ for $l \notin \{k,k+1\}$. Then clearly $\sigma$ and $\tau$ are the only two permutations that order the point cloud $P_\theta(X^t)$, and in particular $k_{i,j}(X^t,\theta)$ is uniquely defined and equal to $k$, and there exist exactly two distinct permutations $\sigma,\tau \in \frkS_N$ ordering $P_\theta(X^t)$. \newline
    Assume now that $\sca{H_j}{\theta} < \sca{H_i}{\theta}$. Then $\theta \in S_\sigma^r$ with $t = t_\sigma^r(\theta)$, and similarly $\theta \in S_\tau^l$ with $t = t_\tau^l(\theta)$. Moreover, since $\sca{X_{\sigma(l)}^t}{\theta} \neq \sca{X_{\sigma(l+1)}^t}{\theta}$ for every $l \neq k$, this implies that $t_\sigma^r = t_\tau^l = t_{\sigma,k}$ locally around $\theta$, and in particular, by \eqref{eq:t_sigma_i_gradient}, we have 
    \begin{equation}
        \nabla t_\sigma^r(\theta) = \nabla t_\tau^l(\theta) = \nabla t_{\sigma,k}(\theta) = -\frac{\Delta_{\sigma,k}X^t}{\sca{\Delta_{\sigma,k}H}{\theta}} = \frac{X_i^t - X_j^t}{\sca{H_j-H_i}{\theta}}.
    \end{equation}
    Therefore, we have
    \begin{align}
        \sum_{\substack{\sigma \in \frkS_N \\ t_\sigma^r(\theta) = t}} \frac{g'_{\theta,\sigma}(t)}{\|\nabla t_\sigma^r(\theta)\|} - \sum_{\substack{\sigma \in \frkS_N \\ t_\sigma^l(\theta) = t}} \frac{g'_{\theta,\sigma}(t)}{\|\nabla t_\sigma^l(\theta)\|} &= \frac{g'_{\theta,\sigma}(t)}{\|\nabla t_\sigma^r(\theta)\|} - \frac{g'_{\theta,\tau}(t)}{\|\nabla t_\tau^l(\theta)\|} \\
        &= \frac{\sca{H_i-H_j}{\theta}}{\|X_i^t - X_j^t\|} (g'_{\theta,\sigma}(t) - g'_{\theta,\tau}(t)) \\
        &= \frac{\sca{H_i-H_j}{\theta}}{N\|X_i^t - X_j^t\|} \sum_{l=1}^N (b_{\theta,\tau^{-1}(l)} - b_{\theta,\sigma^{-1}(l)}) \sca{\theta}{H_l} \\
        &= \frac{\sca{H_i-H_j}{\theta}^2}{N\|X_i^t-X_j^t\|} (b_{\theta,k+1} - b_{\theta,k}), \label{eq:l_304_diff_bary_integrand}
    \end{align}
    where we used \eqref{eq:g_theta_sigma_der} to obtain the third line, and with $k = k_{i,j}(X^t,\theta)$. In the case where $\sca{H_j}{\theta} > \sca{H_i}{\theta}$, we have instead $\theta \in S_\tau^r$ and $\theta \in S_\sigma^l$, and we can similarly show that \eqref{eq:l_304_diff_bary_integrand} holds. Finally, if $\sca{H_i}{\theta} = \sca{H_j}{\theta}$, then \eqref{eq:l_290_ordering_one_coincidence} still holds when $t$ is replaced by $t+\delta$ with $\delta$ small enough. In particular, $t$ is equal to neither $t_\sigma^l(\theta)$, $t_\sigma^r(\theta)$, $t_\tau^l(\theta)$ or $t_\tau^r(\theta)$, so that \eqref{eq:l_304_diff_bary_integrand} again holds, since both sides evaluate to zero (because the two sums on the left side are empty, and because of the factor $\sca{H_i-H_j}{\theta} = 0$ on the right side). Injecting \eqref{eq:l_304_diff_bary_integrand} into \eqref{eq:l_286_h_expression}, we thus obtain that 
    \begin{equation}
        h(t) = \frac{1}{Nd} \|H\|^2 - \frac{C_d}{N} \sum_{i < j} \int_{S_{i,j}^t} \frac{\sca{H_i-H_j}{\theta}^2(b_{\theta,k_{ij}(X^t,\theta)+1} - b_{\theta,k_{ij}(X^t,\theta)})}{\|X_i^t-X_j^t\|} \dd\cH^{d-2}(\theta).
    \end{equation}
    This finishes the proof.
\end{proof}

We now prove that the map $\Phi$ is continuous.

\begin{lemma} \label{lemma:phi_is_continuous}
    The function $\Phi : \Omega \times (\R^d)^N \to \R$ is continuous.
\end{lemma}

\begin{proof}
    Let $(X^{(n)},H^{(n)})_n$ be a sequence in $\Omega \times (\R^d)^N$ converging to $(X,H) \in \Omega \times (\R^d)^N$. We want to show that $\Phi(X^{(n)},H^{(n)}) \xrightarrow[n \to +\infty]{} \Phi(X,H)$. We only need to check the convergence for each term of the sum in \eqref{eq:def_phi_hessian}. Let thus $i < j$ be fixed. Define for every $n > 0$ the equator $S_{i,j}^n = \left\{\sca{X_i^{(n)}-X_j^{(n)}}{\theta} = 0\right\}$, and similarly $S_{ij} = \{\sca{X_i-X_j}{\theta} = 0\}$. For every $n > 0$, fix an orthogonal map $R_{ij}^{(n)} \in O(\R^d)$ such that $R_{ij}^{(n)}\left(\frac{X_i-X_j}{\|X_i-X_j\|}\right) = \frac{X_i^{(n)}-X_j^{(n)}}{\|X_i^{(n)}-X_j^{(n)}\|}$, $R_{ij}^{(n)}(S_{ij}) = S_{ij}^{(n)}$, and $R_{ij}^{(n)} \to \Id$. Then for every $n > 0$, it holds
    \begin{multline}
        \int_{S_{ij}^{(n)}} \sca{H_i^{(n)} - H_j^{(n)}}{\theta}^2 (b_{\theta,k_{ij}(X^{(n)},\theta)+1} - b_{\theta,k_{ij}(X^{(n)},\theta)}) \dd\cH^{d-2}(\theta) \\
        = \int_{S_{ij}} \sca{H_i^{(n)} - H_j^{(n)}}{R_{ij}^{(n)}(\theta)}^2 (b_{R_{ij}^{(n)}(\theta),k_{ij}(X^{(n)},R_{ij}^{(n)}(\theta))+1} - b_{R_{ij}^{(n)}(\theta),k_{ij}(X^{(n)},R_{ij}^{(n)}(\theta))}) \dd\cH^{d-2}(\theta) \label{eq:l_321_integral_for_Xn}
    \end{multline}
    Just as in \Cref{rk:sw_hessian_well_defined}, define an equivalence relation $\sim$ on pairs $i<j$ by $(i,j) \sim (k,l)$ iff $X_i-X_j$ and $X_k-X_l$ are collinear. Let $\theta \in S_{ij}$ such that $\theta \notin S_{kl}$ for every $(k,l) \not\sim (i,j)$ (since $X \in \Omega$, $k_{ij}(X,\theta)$ is uniquely defined, and $\cH^{d-2}$-almost every $\theta \in S_{ij}$ satisfies this, see \Cref{rk:sw_hessian_well_defined}). Let then $k = k_{ij}(X,\theta)$ and $\sigma \in \frkS_N$ be such that $\{\sigma(k),\sigma(k+1)\} = \{i,j\}$ and $\sca{X_{\sigma(1)}}{\theta} \leq \ldots \leq \sca{X_{\sigma(k-1)}}{\theta} < \sca{X_{\sigma(k)}}{\theta} = \sca{X_{\sigma(k+1)}}{\theta} < \sca{X_{\sigma(k+2)}}{\theta} \leq \ldots \leq \sca{X_{\sigma(N)}}{\theta}$. Since for every $l$, $\sca{X_{\sigma(l)}^{(n)}}{R_{ij}^{(n)}(\theta)} \to \sca{X_{\sigma(l)}}{\theta}$, we deduce that for large enough $n$, it holds $k_{ij}(X^{(n)},R_{ij}^{(n)}(\theta)) = k = k_{ij}(X,\theta)$. In particular, since the barycenter maps $\theta \mapsto b_{\theta,l}$ are continuous and thus bounded by \Cref{prop:barycenter_maps_lipschitz}, by dominated convergence, the integral \eqref{eq:l_321_integral_for_Xn} converges to
    \begin{equation}
        \int_{S_{ij}} \sca{H_i-H_j}{\theta}^2(b_{\theta,k_{ij}(X,\theta)+1} - b_{\theta,k_{ij}(X,\theta)}) \dd\cH^{d-2}(\theta).
    \end{equation}
    This shows that $\Phi(X^{(n)},H^{(n)}) \to \Phi(X,H)$, and this finishes the proof.
\end{proof}

We need furthermore one final lemma to extend the $C^2$ regularity on the whole set $\Omega$: 
\begin{lemma} \label{lemma:line_from_omegaprime_touch_omega_finite_times}
    Fix $X \in \Omega'$, $H \in (\R^d)^N$, and $T > 0$ such that $X+tH \in \Omega$ for every $t \in (-T,T)$. Then, the set $\{t \in (-T,T) \setcond X+tH \notin \Omega'\}$ is finite.
\end{lemma}

\begin{proof}
    Denote $A := \{t \in (-T,T) \setcond X+tH \notin \Omega'\}$. Let $I$ be the set of pairs of pairs of indices $((i,j),(k,l))$ with $i<j$, $k<l$ and $\{i,j\} \neq \{k,l\}$. Then, a point cloud $Y \in \Omega$ is in $\Omega'$ if and only if $(Y_i - Y_j) \wedge (Y_k - Y_l) \neq 0$ for every $((i,j),(k,l)) \in I$, where $\wedge$ denotes the exterior product. Thus, we have $A = \bigcup_{((i,j),(k,l) \in I} A_{i,j,k,l}$ where $A_{i,j,k,l} = \{ t \in (-T,T) \setcond (X^t_i - X^t_j) \wedge (X_k^t - X^t_l) = 0 \}$. But every $A_{i,j,k,l}$ is finite: indeed, for every $t \in \R$, we have
    \begin{align}
        (X^t_i - X^t_j) \wedge (X_k^t - X^t_l) &= (X_i - X_j) \wedge (X_k - X_l) \\
        &\quad + t[(X_i - X_j) \wedge (H_k - H_l) + (H_i - H_j) \wedge (X_k - X_l)] \\
        &\quad + t^2 (H_i - H_j) \wedge (H_k - H_l).
    \end{align}
    Thus, the coordinates in any given basis of $(X^t_i - X^t_j) \wedge (X_k^t - X^t_l)$ are second order polynomials in $t$, at least one of which is nonzero since $(X_i - X_j) \wedge (X_k - X_l) \neq 0$ in virtue of $X \in \Omega'$. Therefore $A_{i,j,k,l}$ is finite, and contains at most two elements. In particular $A$ is finite as a finite union of finite sets.
\end{proof}

\begin{proof}[Proof of \Cref{th:sw_hessian}]
    Let $X \in \Omega'$ be fixed. Fix $H \in (\R^d)^N$, and let $T > 0$ be such that $X + tH \in \Omega'$ for every $t \in (-T,T)$. Then, by \Cref{prop:sw_weak_second_derivative_line}, \Cref{lemma:weak_second_derivative_given_by_hessian} and \Cref{lemma:phi_is_continuous}, we know that the map $t \in (-T,T) \mapsto F(X+tH)$ is weakly twice differentiable, with continuous weak second derivative given by $t \mapsto \Phi(X+tH,H)$. This is enough to prove that $F$ is $C^2$ on $\Omega'$ with Hessian given by $\Phi$. \newline
    We now want to prove that $F$ is $C^2$ on $\Omega$. First, note that if we let again $X \in \Omega'$, but this time only assume that $X+tH \in \Omega$ (instead of $\Omega'$) for every $t \in (-T,T)$, then it is a direct consequence of what we have just shown and \Cref{lemma:line_from_omegaprime_touch_omega_finite_times} that $t \in (-T,T) \mapsto F(X+tH)$ is still weakly twice differentiable, with continuous weak second derivative given again by $t \mapsto \Phi(X+tH,H)$. Now, if we fix $X \in \Omega$ and $H \in (\R^d)^N$, using that $\Omega$ is open and $\Omega'$ is dense in $\Omega$, there exists a sequence $(X^m)_m$ in $\Omega'$ converging to $X$ and $T > 0$ such that $X^m+tH \in \Omega$ for every $t \in (-T,T)$ and $m > 0$. Therefore, for every test function $\varphi \in C_c^\infty(-T,T)$, we have, by continuity of $\Phi$ on $\Omega \times (\R^d)^N$ (\Cref{lemma:phi_is_continuous}) and of $F$, 
    \begin{align}
        \int_{-T}^T F(X+tH) \varphi''(t) \dd t &= \lim_{m \to +\infty} \int_{-T}^T F(X^m+tH) \varphi''(t) \dd t \\
        &= \lim_{m \to +\infty} \int_{-T}^T \Phi(X^m+tH,H) \varphi(t) \dd t \\
        &= \int_{-T}^T \Phi(X+tH,H) \varphi(t) \dd t.
    \end{align}
    Thus $t \in (-T,T) \mapsto F(X+tH)$ is weakly twice differentiable, with continuous weak second derivative given again by $t \mapsto \Phi(X+tH,H)$. This is again enough to prove that $F$ is $C^2$ on $\Omega$ with Hessian given by $\Phi$.
\end{proof}

We finally exhibit a counter-example showing that in general, $F$ cannot be expected to be $C^2$ on all of $(\R^d)^N \setminus \Delta_N$:

\begin{proposition} \label{prop:sw_C2_counterexample}
    Assume that $d = 2$, $N = 3$, and $\rho = \frac 13 (\delta_{(0,-1)}+\delta_{(0,0)}+\delta_{(0,2)})$, and let $X \in (\R^2)^3$ be given by $X_1 = (-1,0)$, $X_2 = (0,0)$ and $X_3 = (1,0)$. Then $F$ is not $C^2$ at the point $X$.
\end{proposition}

\begin{proof}
    Let $e_1,e_2 \in \R^2$ denote the canonical basis of $\R^2$. Consider the perturbation $H \in (\R^2)^3$ given by $H_1 = H_3 = 0$ and $H_2 = e_2$. For every $\veps \in \R$, let $X^\veps := X+\veps H$, so that $X^\veps \in \Omega$ when $\veps \neq 0$. We aim to show that 
    \begin{equation}
        \lim_{\veps \to 0^+} \sca{\nabla^2 F(X^\veps)H}{H} \neq \lim_{\veps \to 0^-} \sca{\nabla^2 F(X^\veps)H}{H}.
    \end{equation}
    For every $\theta \in \bS^1$ in the upper half-plane (i.e. $\theta_2 > 0$), we have $b_{\theta,1} = -\theta_2$, $b_{\theta,2} = 0$ and $b_{\theta,3} = 2\theta_2$. For every $\veps \neq 0$, for every $1 \leq i < j \leq 3$, we let $\theta^\veps_{ij} \in \bS^1$ be orthogonal to $X_i^\veps - X_j^\veps$ and in the upper half-plane, and we set $k_{ij}^\veps := k_{ij}(X^\veps,\theta_{ij}^\veps)$. Then, if $\veps > 0$, we have $k_{12}^\veps = k_{23}^\veps = 2$ and $k_{13}^\veps = 1$, while if $\veps < 0$, we have $k_{12}^\veps = k_{23}^\veps = 1$ and $k_{13}^\veps = 2$. By \eqref{eq:sw_hessian_2d}, we have for every $\veps \neq 0$ that
    \begin{align}
        \sca{\nabla^2 F(X^\veps)H}{H} &= \frac{1}{2N}\|H\|^2 - \frac{1}{\pi N} \sum_{i < j} \frac{\sca{H_i-H_j}{\theta^\veps_{ij}}^2}{\|X^\veps_i-X^\veps_j\|}(b_{\theta^\veps_{ij},k^\veps_{ij}+1} - b_{\theta^\veps_{ij},k^\veps_{ij}}) \\
        &= \frac 16 - \frac{1}{3\pi} \left(\frac{\sca{e_2}{\theta_{12}^\veps}^2}{\sqrt{1+\veps^2}} (b_{\theta_{12}^\veps,k_{12}^\veps+1}-b_{\theta_{12}^\veps,k_{12}^\veps}) + \frac{\sca{e_2}{\theta_{23}^\veps}^2}{\sqrt{1+\veps^2}} (b_{\theta_{23}^\veps,k_{23}^\veps+1}-b_{\theta_{23}^\veps,k_{23}^\veps})\right)
    \end{align}
    Evaluating this for $\veps > 0$, we have
    \begin{align}
        \sca{\nabla^2 F(X^\veps)H}{H} &= \frac 16 - \frac{1}{3\pi} \left(\frac{\sca{e_2}{\theta_{12}^\veps}^2}{\sqrt{1+\veps^2}} (b_{\theta_{12}^\veps,3}-b_{\theta_{12}^\veps,2}) + \frac{\sca{e_2}{\theta_{23}^\veps}^2}{\sqrt{1+\veps^2}} (b_{\theta_{23}^\veps,3}-b_{\theta_{23}^\veps,2})\right) \\
        &= \frac 16 - \frac{1}{3\pi} \left(\frac{2\sca{e_2}{\theta_{12}^\veps}^3}{\sqrt{1+\veps^2}} + \frac{2\sca{e_2}{\theta_{23}^\veps}^3}{\sqrt{1+\veps^2}} \right) \xrightarrow[\veps \to 0^+]{} \frac 16 - \frac{4}{3\pi}
    \end{align}
    using the fact that $\theta_{ij}^\veps \to e_2$ when $\veps \to 0$. Similarly, evaluating for $\veps < 0$, we obtain
    \begin{align}
        \sca{\nabla^2 F(X^\veps)H}{H} &= \frac 16 - \frac{1}{3\pi} \left(\frac{\sca{e_2}{\theta_{12}^\veps}^2}{\sqrt{1+\veps^2}} (b_{\theta_{12}^\veps,2}-b_{\theta_{12}^\veps,1}) + \frac{\sca{e_2}{\theta_{23}^\veps}^2}{\sqrt{1+\veps^2}} (b_{\theta_{23}^\veps,2}-b_{\theta_{23}^\veps,1})\right) \\
        &= \frac 16 - \frac{1}{3\pi} \left(\frac{\sca{e_2}{\theta_{12}^\veps}^3}{\sqrt{1+\veps^2}} + \frac{\sca{e_2}{\theta_{23}^\veps}^3}{\sqrt{1+\veps^2}} \right) \xrightarrow[\veps \to 0^-]{} \frac 16 - \frac{2}{3\pi}.
    \end{align}
    This proves $\lim_{\veps \to 0^+} \sca{\nabla^2 F(X^\veps)H}{H} \neq \lim_{\veps \to 0^-} \sca{\nabla^2 F(X^\veps)H}{H}$, and thus $F$ cannot be $C^2$ at $X$.
\end{proof}

\section{Local Minima of the Sliced-Wasserstein} \label{sec:local_minima}

In this section, we investigate the properties of the local minima of $F$ and their measure-theoretic weak limits, for target measures $\rho \in \cP_2(\R^d)$ satisfying the following assumption:
\begin{assumption} \label{assumption:bounded_proj_densities}
    There exists $\alpha > 0$ such that, for every $\theta \in \bS^{d-1}$, the projection $\rho_\theta$ is absolutely continuous with density $\leq \alpha$.
\end{assumption}

First, in \Cref{subsec:nonconcentration}, we use the expression of the Hessian that we previously computed in \Cref{sec:sw_hessian} to derive various non-concentration results satisfied by local minima of $F$, which will be useful in the rest of the section. Then, in \Cref{subsec:local_minima}, we state and prove \Cref{th:sw_no_aligned_local_minima}, which shows that if $\rho$ has compact support, then for large enough $N$, $F$ does not admit local minima consisting of aligned points. Finally, in \Cref{subsec:limits_local_min}, we investigate the weak limits of the local minima of $F$ when the number of particles $N$ goes to infinity. We show in particular that such limits have no atoms, have finite 1-Riesz energy (\Cref{prop:limit_of_local_min_nonconcentration}) and give no mass to sets of finite $\cH^1$-measure (\Cref{cor:limit_of_local_min_no_h1_mass}).
\medbreak
In the following, for every nonzero vector $Z \in \R^d$, we denote $P_Z^\perp : \R^d \to \R^d$ the orthogonal projection on the hyperplane $(\R Z)^\perp$, which is given by $P_Z^\perp(X) := X - \frac{\sca{X}{Z}}{\|Z\|^2}Z$ for every $X \in \R^d$.

\subsection{Non-concentration results} \label{subsec:nonconcentration}

A first direct consequence of \Cref{assumption:bounded_proj_densities} is that the local minima of $F$ lie outside the generalized diagonal:

\begin{proposition} \label{prop:no_local_min_on_diagonal}
    If $\rho$ satisfies \Cref{assumption:bounded_proj_densities}, then $F$ has no local minima on $\Delta_N$.
\end{proposition}

\begin{proof}
    Fix a point cloud $X \in \Delta_N$. We want to show that it is not a local minimum. There exists a pair of indices $i \neq j$ such that $X_i = X_j$. Fix any $v \in \R^d \setminus \{0\}$ and consider the perturbation $H \in (\R^d)^N$ defined by $H_i = -H_j = v$ and $H_k = 0$ for $k\neq i,j$, and denote $X^t := X+tH$ for every $t \in \R$. \newline
    Fix $\theta \in \bS^{d-1}$, and assume that $\sca{\theta}{v} \geq 0$. Let $\sigma \in \frkS_N$ be such that $\sca{X_{\sigma(1)}}{\theta} \leq \ldots \leq \sca{X_{\sigma(N)}}{\theta}$. Let $a<b$ be such that $\{a,a+1,\ldots,b\} = \{k \setcond \sca{X_{\sigma(k)}}{\theta} = \sca{X_i}{\theta}\}$. Then we can choose $\sigma$ so that $\sigma(b) = i$ and $\sigma(a) = j$. Then, we have for every $t > 0$,
    \begin{align}
        \W_2^2(\mu_{P_\theta(X^t)},\rho_\theta) &\leq \frac 1N \sum_{k=1}^N \int |\sca{X_{\sigma(k)}^t}{\theta} - x|^2 \dd\rho_{\theta,k}(x) \\
        &\leq \frac 1N \int |\sca{X_j-tv}{\theta} - x|^2 \dd\rho_{\theta,a}(x) + \frac 1N \int |\sca{X_i+tv}{\theta} - x|^2 \dd\rho_{\theta,b}(x) \\
        &\quad + \frac 1N \sum_{\substack{k=1 \\ k \neq a,b}}^N \int |\sca{X_{\sigma(k)}}{\theta} - x|^2 \dd\rho_{\theta,k}(x) \\
        &\leq \frac{2t^2}{N}\sca{v}{\theta}^2 - \frac{2t}{N}(b_{\theta,b}-b_{\theta,a})\sca{v}{\theta} + \W_2^2(\mu_{P_\theta(X)},\rho_\theta)
    \end{align}
    where we used \eqref{eq:w2_1d_as_min_over_sigma} to obtain the first inequality, and \eqref{eq:w2_1d_semidiscrete_explicit} and the definition of the barycenters $b_{\theta,k}$ to obtain the third inequality. Now, since $\rho$ satisfies \Cref{assumption:bounded_proj_densities}, by \citep[Lemma B.4]{vauthier2025towards}, we have $b_{\theta,k+1}-b_{\theta,k} \geq \frac{1}{\alpha N}$ for every $k \in \{1,\ldots,N-1\}$, so that we obtain
    \begin{equation}
        \W_2^2(\mu_{P_\theta(X^t)},\rho_\theta) \leq \frac{2t^2}{N}\sca{v}{\theta}^2 - \frac{2t}{N^2\alpha}|\sca{v}{\theta}| + \W_2^2(\mu_{P_\theta(X)},\rho_\theta).
    \end{equation}
    By a similar reasoning, this equation also holds when $\sca{v}{\theta} \leq 0$. Thus, integrating it over $\bS^{d-1}$, we obtain for every $t>0$
    \begin{equation}
        F(X+tH) \leq \frac{t^2}{Nd} \|v\|^2 - \frac{t}{N^2\alpha} \int |\sca{v}{\theta}| \dd\theta + F(X).
    \end{equation}
    Now, since $v \neq 0$, we have $\int |\sca{v}{\theta}| \dd\theta > 0$, and we deduce that $F(X+tH) < F(X)$ for small enough $t > 0$, so that $X$ is not a local minimum of $F$. This finishes the proof.
\end{proof}

\begin{remark}
    If $\rho$ satisfies the weaker condition that there exists a set $\Theta \subseteq \bS^{d-1}$ of positive $\cH^{d-1}$-measure such that $m := \inf_{\theta \in \Theta} \inf_k (b_{\theta,k+1}-b_{\theta,k}) > 0$, then the proof of \Cref{prop:no_local_min_on_diagonal} can be adapted to show that in this case, $F$ also doesn't have local minima on $\Delta_N$.
\end{remark}

The following proposition provides an upper bound for the Hessian of $F$, which has a simpler expression depending only on an upper bound on the densities of the projections $\rho_\theta$ of the target measure.

\begin{proposition} \label{prop:sw_hessian_upper_bound}
    Assume that $\rho$ satisfies \Cref{assumption:bounded_proj_densities} for $\alpha > 0$. Then the Hessian of $F$ satisfies
    \begin{equation}
        \sca{\nabla^2 F(X)H}{H} \leq h_{\alpha}(X,H), \quad (X,H) \in \Omega \times (\R^d)^N,
    \end{equation}
    where $h_{\alpha}$ is the function given by
    \begin{equation} \label{eq:h_alpha_def}
        h_{\alpha}(X,H) := \frac{1}{Nd}\|H\|^2 - \frac{C_d}{N^2\alpha} \sum_{i < j} \frac{\|P_{X_i-X_j}^\perp(H_i-H_j)\|^2}{\|X_i-X_j\|} 
    \end{equation}
    for every $X \notin \Delta_N$ and $H \in (\R^d)^N$, where $C_d$ is the constant given by
    \begin{equation}
        C_d = \frac{\cH^{d-2}(\bS^{d-2})}{(d-1)\cH^{d-1}(\bS^{d-1})}.
    \end{equation}
\end{proposition}

\begin{proof}
    By \citep[Lemma B.4]{vauthier2025towards}, we have $b_{\theta,i+1}-b_{\theta,i} \geq \frac{1}{\alpha N}$ for every $\theta \in \bS^{d-1}$ and $i \in \{1,\ldots,N-1\}$. Applying this inequality to \eqref{eq:sw_hessian}, we obtain for every $X \in \Omega$ and $H \in (\R^d)^N$,
    \begin{equation} \label{eq:l_382_sw_hess_int_upper_bound}
        \sca{\nabla^2 F(X)H}{H} \leq \frac{1}{Nd}\|H\|^2 - \frac{c_d}{N^2\alpha} \sum_{i < j} \int_{\{\sca{X_i-X_j}{\theta}=0\}} \frac{\sca{H_i-H_j}{\theta}^2}{\|X_i-X_j\|} \dd\cH^{d-2}(\theta)
    \end{equation}
    with $c_d = 1/\cH^{d-1}(\bS^{d-1})$. Now, if $i < j$ is fixed, the equator $\{\sca{X_i-X_j}{\theta} = 0\} \subseteq \bS^{d-1}$ is isomorphic to $\bS^{d-2}$, and since, for every vector $x \in \R^m$ it holds $\int_{\bS^{m-1}} \sca{x}{\theta}^2 \dd\theta = \frac 1m \|x\|^2$, we have
    \begin{align}
        \int_{\{\sca{X_i-X_j}{\theta}=0\}} \sca{H_i-H_j}{\theta}^2 \dd\cH^{d-2}(\theta) &= \int_{\{\sca{X_i-X_j}{\theta}=0\}} \sca{P_{X_i-X_j}^\perp(H_i-H_j)}{\theta}^2 \dd\cH^{d-2}(\theta) \\
        &= \frac{\cH^{d-2}(\bS^{d-2})}{d-1} \|P_{X_i-X_j}^\perp(H_i-H_j)\|^2.
    \end{align}
    Plugging this into the previous inequality, we obtain
    \begin{equation}
        \sca{\nabla^2 F(X)H}{H} \leq \frac{1}{Nd} \|H\|^2 - \frac{\cH^{d-2}(\bS^{d-2})}{(d-1)\cH^{d-1}(\bS^{d-1})N^2\alpha} \sum_{i < j} \frac{\|P_{X_i-X_j}^\perp(H_i-H_j)\|^2}{\|X_i-X_j\|} = h_\alpha(X,H).
    \end{equation}
    This finishes the proof.
\end{proof}

\begin{remark} \label{rk:sw_sliced_uniform_is_C2}
    If $\rho \in \cP(\R^2)$ is the unique probability measure such that $\rho_\theta = \frac 12 \cL^1_{|[-1,1]}$ for every $\theta \in \bS^1$, then we have $b_{\theta,i} = -1 + \frac{2i-1}{N}$ for every $\theta \in \bS^1$ and $i=1,\ldots,N$. As a consequence, we have $b_{\theta,i+1}-b_{\theta,i} = \frac{2}{N}$ for every $\theta,i$, and the inequality \eqref{eq:l_382_sw_hess_int_upper_bound} becomes an equality with $\alpha = 1/2$. The reasoning of the proof of \Cref{prop:sw_hessian_upper_bound} then implies that $\sca{\nabla^2 F(X)H}{H} = h_{1/2}(X,H)$ for every $(X,H) \in \Omega \times (\R^d)^N$. In particular, since for every $\alpha > 0$, $h_\alpha$ is clearly $C^2$ on $((\R^d)^N \setminus \Delta_N) \times (\R^d)^N$, this implies that $F$ is also $C^2$ not just on $\Omega$ but at every $X \notin \Delta_N$, with its Hessian given by $h_{1/2}(X,\cdot)$.
\end{remark}

Note that for every $X \in (\R^d)^N \setminus \Delta_N$, the function $h_\alpha(X,\cdot)$ is a quadratic form on $(\R^d)^N$. From it, we can obtain a necessary condition for the point $X$ to be a local minimum of $F$ (even if $X \notin \Omega$!): 

\begin{corollary} \label{cor:sw_local_min_implies_h_alpha_positive}
    Assume that $\rho$ satisfies \Cref{assumption:bounded_proj_densities} with $\alpha > 0$, and let $X \notin \Delta_N$ be a local minimum of $F$. Then the quadratic form $h_\alpha(X,\cdot)$ is positive semidefinite.
\end{corollary}

\begin{proof}
    Let $X \notin \Delta_N$ be a local minimum of $F$ such that $h_\alpha(X,\cdot)$ is not positive semidefinite. Then, there exists $H \in (\R^d)^N$ such that $h_\alpha(X,H) < 0$. Using the continuity of $h_\alpha$, we can thus pick $C > 0$, $t_0 > 0$ and $H \in (\R^d)^N \setminus \{0\}$ such that for every $t \in [-t_0,t_0]$, $h_\alpha(X+tH,H) \leq -C$, and $X+tH \in \Omega$ if $t \neq 0$ (this is a consequence of \Cref{lemma:directional_density_of_omega} below and the fact that $\{H \setcond h_\alpha(X,H) < 0\}$ is non-empty and open). Define then the function $\varphi : [-t_0,t_0] \to \R$ by $\varphi(t) := F(X+tH)$. We know that $\varphi$ is $C^1$ with $\varphi'(0) = \sca{\nabla F(X)}{H} = 0$, and moreover, for every $t \in [-t_0,t_0] \setminus \{0\}$, since $X+tH \in \Omega$, $\varphi$ is $C^2$ at $t$, and by \Cref{prop:sw_hessian_upper_bound} we have $\varphi''(t) = \sca{\nabla^2 F(X+tH)H}{H} \leq h_\alpha(X+tH,H) \leq -C$. Therefore, for every $t \in (0,t_0]$, we have
    \begin{equation}
        \varphi(t) = \varphi(0) + \int_0^t \varphi'(s) \dd s = \varphi(0) + \int_0^t \int_0^s \varphi''(u) \dd u \dd s \leq \varphi(0) - C \int_0^t \int_0^s \dd u \dd s \leq \varphi(0) - \frac{C}{2}t^2
    \end{equation}
    and we can similarly show that this inequality holds for $t \in [-t_0,0)$. As a consequence, we have $F(X+tH) \leq F(X) - \frac{C}{2}t^2$ for $t$ small enough, and $X$ is not a local minimum of $F$. This finishes the proof.
\end{proof}

\begin{lemma} \label{lemma:directional_density_of_omega}
    Let $X \notin \Delta_N$, then for almost every $H \in (\R^d)^N$, for every $t \neq 0$ small enough, $X+tH \in \Omega$.
\end{lemma}

\begin{proof}
    Denote $A$ the set of such $H \in (\R^d)^N$. Note that a triple of points $x,y,z \in \R^d$ are aligned if and only if $(x-z) \wedge (y-z) = 0$, where $\wedge$ denotes the exterior product. Let $H \in (\R^d)^N$ be fixed, then, for every $t \in \R$ and every triple of indices $i,j,k$, denoting $X^t := X+tH$, it holds
    \begin{equation}
        (X_i^t - X_k^t) \wedge (X_j^t - X_k^t) = (X_i - X_k) \wedge (X_j - X_k)  + t L_{X,i,j,k}(H) + t^2 (H_i - H_k) \wedge (H_j - H_k)
    \end{equation}
    with $L_{X,i,j,k}(H) := (X_i - X_k) \wedge (H_j - H_k) + (H_i - H_k) \wedge (X_j - X_k)$. In particular, if either $X_i,X_j,X_k$ are not aligned (so that $(X_i - X_k) \wedge (X_j - X_k) \neq 0$) or $L_{X,i,j,k}(H) \neq 0$, then $X_i^t,X_j^t,X_k^t$ are not aligned for every $t \neq 0$ small enough. From this, since the $L_{X,i,j,k}(H)$ are linear maps in $H$, denoting $I$ the set of indices $1 \leq i < j < k \leq N$ such that $X_i,X_j,X_k$ are aligned, we deduce
    \begin{equation}
        (\R^d)^N \setminus A \subseteq \bigcup_{(i,j,k) \in I} \ker L_{X,i,j,k}.
    \end{equation}
    Moreover, the linear maps $L_{X,i,j,k}$ are nonzero. Indeed, since $X_i \neq X_k$, taking $H_i = H_k = 0$ and any $H_j$ not collinear with $X_i-X_k$, we have $L_{X,i,j,k}(H) = H_j \wedge (X_i - X_k) \neq 0$. Thus $(\R^d)^N \setminus A$ is contained in a finite union of proper linear subspaces of $(\R^d)^N$, and it has zero Lebesgue measure.
\end{proof}

We can further simplify the criterion of \Cref{cor:sw_local_min_implies_h_alpha_positive} by computing the trace of the quadratic form $h_\alpha(X,\cdot)$. First, the matrix associated to the quadratic form $H \mapsto \frac{1}{Nd}\|H\|^2$ is $\frac{1}{Nd}I_{Nd}$, with trace $1$. Now, given $i < j$, we want to compute the trace of $Q_{i,j} : (H_i,H_j) \mapsto \|P_{X_i-X_j}^\perp(H_i-H_j)\|^2$. Let $P := P_{X_i-X_j}^\perp$, it is an orthogonal projector of rank $d-1$. Then, for every $H_i,H_j \in \R^d$, it holds
\begin{equation}
    Q_{i,j}(H_i,H_j) = \|P(H_i-H_j)\|^2 = (H_i^T,H_j^T) \left(\begin{array}{cc} P & -P \\ -P & P\end{array}\right) \left(\begin{array}{c} H_i \\ H_j \end{array}\right)
\end{equation}
so that $\Tr(Q_{i,j}) = 2\Tr(P) = 2(d-1)$. Thus, the trace of $h_\alpha(X,\cdot)$ is given by:
\begin{equation} \label{eq:hessian_upper_bound_trace}
    \Tr(h_{\alpha}(X,\cdot)) = 1 - \frac{2\cH^{d-2}(\bS^{d-2})}{\cH^{d-1}(\bS^{d-1})}\frac{1}{N^2\alpha} \sum_{i<j} \frac{1}{\|X_i-X_j\|}.
\end{equation}

\begin{corollary} \label{cor:sw_local_min_necessary_cond}
    Assume that $\rho$ satisfies \Cref{assumption:bounded_proj_densities} with $\alpha > 0$, and let $X \notin \Delta_N$ be a local minimum of $F$. Then it holds
    \begin{equation} \label{eq:sw_local_min_necessary_cond}
        \frac{1}{N^2} \sum_{i < j} \frac{1}{\|X_i-X_j\|} \leq \frac{\alpha}{2} \frac{\cH^{d-1}(\bS^{d-1})}{\cH^{d-2}(\bS^{d-2})}.
    \end{equation}
\end{corollary}

\begin{proof}
    Assume by contradiction that \eqref{eq:sw_local_min_necessary_cond} doesn't hold. By \eqref{eq:hessian_upper_bound_trace}, this directly implies that $\Tr(h_\alpha(X,\cdot)) < 0$, so that $h_\alpha(X,\cdot)$ is not semidefinite positive. Thus, by \Cref{cor:sw_local_min_implies_h_alpha_positive}, $X$ is not a local minimum of $F$. This finishes the proof.
\end{proof}

We can finally deduce another necessary condition, taking the form of a Frostman-like bound, satisfied by local minima:

\begin{corollary} \label{cor:local_min_frostman_bound}
    Assume that $\rho$ satisfies \Cref{assumption:bounded_proj_densities} with $\alpha > 0$, and let $X$ be a local minimum of $F$. Then, denoting $\mu_X$ the empirical measure associated to $X$, for every open ball $\mathring{B}(x,r)$ with $x \in \R^d$ and $r > 0$, we have
    \begin{equation} \label{eq:local_min_frostman_bound}
        \mu_X(\mathring{B}(x,r)) \leq 2\frac{\cH^{d-1}(\bS^{d-1})}{\cH^{d-2}(\bS^{d-2})}\alpha r + \frac{1}{N}. 
    \end{equation}
\end{corollary}

\begin{proof}
    Since $X$ is a local minimum of $F$, by \Cref{prop:no_local_min_on_diagonal}, $X \notin \Delta_N$, and by \Cref{cor:sw_local_min_implies_h_alpha_positive}, $h_\alpha(X,\cdot)$ is semidefinite positive. Fixing $i \in \{1,\ldots,N\}$, if $H \in (\R^d)^N$ is such that $H_j = 0$ for every $j \neq i$, then evaluating \eqref{eq:h_alpha_def} at $(X,H)$, we obtain
    \begin{equation}
        h_\alpha(X,H) = \frac{1}{Nd}\|H_i\|^2 - \frac{C_d}{N^2\alpha} \sum_{j \neq i} \frac{\|P^\perp_{X_i-X_j}(H_i)\|^2}{\|X_i-X_j\|} \geq 0.
    \end{equation}
    where $C_d = \frac{\cH^{d-2}(\bS^{d-2})}{(d-1)\cH^{d-1}(\bS^{d-1})}$. Varying $H_i \in \R^d$, since the $P_{X_i-X_j}^\perp$ are orthogonal projectors, we deduce that the operator
    \begin{equation}
        \frac{1}{Nd} I_d - \frac{C_d}{N^2\alpha} \sum_{j \neq i} \frac{P^\perp_{X_i-X_j}}{\|X_i-X_j\|}
    \end{equation}
    is semidefinite positive. In particular, its trace is nonnegative. Taking the trace of this operator, we thus obtain
    \begin{equation}
        \frac{1}{N} - \frac{(d-1)C_d}{N^2\alpha} \sum_{j \neq i} \frac{1}{\|X_i-X_j\|} \geq 0.
    \end{equation}
    We have thus shown that for every $i=1,\ldots,N$, we have
    \begin{equation} \label{eq:l_698_pointwise_potential_bound}
        \sum_{j \neq i} \frac{1}{\|X_i-X_j\|} \leq \frac{N\alpha}{(d-1)C_d}.
    \end{equation}
    Let thus $x \in \R^d$ and $r > 0$ be fixed, and let $M \in \{0,\ldots,N\}$ be such that $\mu_X(\mathring{B}(x,r)) = M/N$. If $M = 0$, then \eqref{eq:local_min_frostman_bound} is trivially satisfied. We can thus assume that $M > 0$. Fix then $i$ such that $X_i \in \mathring{B}(x,r)$. For each of the $M-1$ indices $j \neq i$ such that $X_j \in \mathring{B}(x,r)$, we then have $\|X_i-X_j\| < 2r$. Thus, we have
    \begin{equation}
        \sum_{j \neq i} \frac{1}{\|X_i-X_j\|} \geq \frac{M-1}{2r}.
    \end{equation}
    Combining this inequality with \eqref{eq:l_698_pointwise_potential_bound}, we have
    \begin{equation}
        \frac{M-1}{2r} \leq \frac{N\alpha}{(d-1)C_d} \Longleftrightarrow \frac{M-1}{N} \leq \frac{2\alpha r}{(d-1)C_d} \Longleftrightarrow \mu_X(\mathring{B}(x,r)) - \frac{1}{N} \leq \frac{2\alpha r}{(d-1)C_d}
    \end{equation}
    and this is exactly \eqref{eq:local_min_frostman_bound}.
\end{proof}

\subsection{Local minima supported on lines} \label{subsec:local_minima}

Thanks to the previous non-concentration results, we can prove the nonexistence of local minima of the Sliced-Wasserstein distance which are supported on a segment:

\begin{theorem} \label{th:sw_no_aligned_local_minima}
    Assume that $\rho$ satisfies \Cref{assumption:bounded_proj_densities} with $\alpha > 0$, and is supported in a ball $B(0,R)$. Then, for $N > 0$ large enough, $F$ admits no local minima $X \in (\R^d)^N$ such that all the $X_i$ are aligned.
\end{theorem}

To prove this theorem, we will need some lemmas:

\begin{lemma} \label{lemma:bound_1d_potential}
    There exists a constant $C > 0$ such that, for large enough $N > 1$, for every $t_1,\ldots,t_N \in \R$, it holds $\sum_{i < j} \frac{1}{|t_i-t_j|} \geq \frac{CN^2\log(N)}{L}$ with $L = \max_{i \neq j} |t_i - t_j|$.
\end{lemma}

\begin{proof}
    Let $t_1,\ldots,t_N \in \R$ be fixed. If $t_i = t_j$ for some $i \neq j$, there is nothing to prove, so without loss of generality we may assume that $0 = t_1 < t_2 < \ldots < t_N = L$. Let $h \in \{1,\ldots,N-1\}$, then we have $\sum_{i=1}^{N-h} (t_{i+h}-t_i) \leq hL$. Indeed, if $N-h \leq h$, this is obvious since $i < j$ implies $t_j-t_i \leq L$, and if $N-h > h$, we have
    \begin{equation}
        \sum_{i=1}^{N-h} t_{i+h} - t_i = \sum_{i=h+1}^N t_i - \sum_{i=1}^{N-h} t_i = \sum_{N-h+1}^N t_i - \sum_{i=1}^h t_i = \sum_{i=1}^h (t_{i+N-h} - t_i) \leq hL.
    \end{equation}
    By the generalized mean inequality, we thus have
    \begin{equation}
        \left(\frac{1}{N-h} \sum_{i=1}^{N-h} \frac{1}{t_{i+h}-t_i}\right)^{-1} \leq \frac{1}{N-h} \sum_{i=1}^{N-h} t_{i+h}-t_i \leq \frac{hL}{N-h}
    \end{equation}
    so that
    \begin{equation}
        \sum_{i=1}^{N-h} \frac{1}{t_{i+h}-t_i} \geq \frac{(N-h)^2}{hL}.
    \end{equation}
    Therefore, we have 
    \begin{align}
        \sum_{i<j} \frac{1}{t_j-t_i} &= \sum_{k=1}^{N-1} \sum_{i=1}^{N-h} \frac{1}{t_{i+k} - t_i} \geq \sum_{k=1}^{N-1} \frac{(N-k)^2}{kL} = \frac{1}{L}\sum_{k=1}^{N-1} \left(\frac{N^2}{k} - 2N + k\right)\\
        &\geq \frac{1}{L} \left(N^2H_{N-1} - \frac{3}{2}N^2 + \frac{3}{2}N\right) = \frac{N^2}{L}a_N
    \end{align}
    with $H_n := \sum_{k=1}^n \frac 1k$ the harmonic series, and $a_n := H_{n-1} - \frac{3}{2} + \frac{3}{2n}$. But $H_n \sim a_n \sim \log(n)$, and this finishes the proof.
\end{proof}

One can in fact refine the previous lemma in order to give more explicit values:

\begin{lemma} \label{lemma:bound_1d_potential_2}
    The sequence $a_N$ is such that $a_N/\log(N)$ is strictly increasing. In particular, for every $N_0 > 1$, \Cref{lemma:bound_1d_potential} holds for $C := a_{N_0}/\log(N_0)$ for every $N \geq N_0$.
\end{lemma}

\begin{proof}
    It is not difficult to check that for every $n > 0$, it holds $a_{n+1}-a_n = \frac{2n-1}{2n(n+1)}$ and $\log(n+1)-\log(n) = \log(1+1/n)$. Therefore, we have for every $N > 1$, since $a_1 = 0$,
    \begin{equation}
        \frac{a_N}{\log(N)} = \frac{\sum_{k=1}^{N-1} \frac{2k-1}{2k(k+1)}}{\sum_{k=1}^{N-1} \log(1+1/k)} = \frac{\sum_{k=1}^{N-1} r_k \log(1+1/k)}{\sum_{k=1}^{N-1} \log(1+1/k)}
    \end{equation}
    with $r_k := \frac{2k-1}{2k(k+1)\log(1+1/k)}$. Thus $a_N/\log(N)$ is a weighted average of the $r_k$, and we only need to prove that the $r_k$ are strictly increasing. For this, note that we have $r_k = f(1/k)$ with
    \begin{equation}
        f(x) := \frac{2x^{-1}-1}{2x^{-1}(x^{-1}+1)\log(1+x)} = \frac{2x-x^2}{2(1+x)\log(1+x)}, \quad x \in (0,1]
    \end{equation}
    Differentiating $f$, we obtain
    \begin{equation}
        f'(x) = \frac{x^2-2x + (2-2x-x^2)\log(1+x)}{2(1+x)^2\log^2(1+x)}.
    \end{equation}
    Note that, since $x^2 - 2x < 0$ for every $x \in (0,1]$, we have $f'(x) < 0$ if $2-2x-x^2 < 0$. Conversely, if $2-2x-x^2 \geq 0$, since $\log(1+x) \leq x$, we have $x^2-2x + (2-2x-x^2)\log(1+x) \leq x^2-2x+(2-2x-x^2)x = -x^3-x^2 < 0$ so $f'(x) < 0$ also. Thus $f$ is strictly decreasing on $(0,1]$, and $r_k = f(1/k)$ is strictly increasing. This finishes the proof.
\end{proof}

\begin{remark}
    In particular, one can check numerically that $a_N \geq 0.5\log(N)$ when $N \geq 4$, and $a_N \geq 0.8\log(N)$ when $N \geq 96$.
\end{remark}


\begin{proof}[Proof (of \Cref{th:sw_no_aligned_local_minima})]
    Let $N \geq 4$, and assume that there exists $X \in (\R^d)^N$ which is a local minimum of $F$ with all $X_i$ aligned. By \Cref{prop:no_local_min_on_diagonal}, $X \notin \Delta_N$. Thus, there exists $Z \in \R^d$, a unit vector $\theta_0 \in \bS^{d-1}$ and $t_1,\ldots,t_N \in \R$ such that $X_i = Z + t_i\theta_0$ for every $i=1,\ldots,N$. \newline
    Since $X$ is a local minimum of $F$, we have $\nabla F(X) = 0$, so that we have $X_i \in B(0,dR)$ for every $i$ (using \Cref{prop:sw2_diff} and the fact that, since $\rho$ is supported in $B(0,R)$, the barycenters satisfy $|b_{\theta,k}| \leq R$). Thus, we have $|t_i-t_j| \leq 2dR$ for every $i \neq j$, so that by \Cref{lemma:bound_1d_potential_2} and the remark after it, since $N \geq 4$, we have
    \begin{equation}
        \sum_{i<j} \frac{1}{\|X_i-X_j\|} = \sum_{i<j} \frac{1}{|t_i-t_j|} \geq \frac{N^2\log(N)}{4dR}.
    \end{equation}
    But since $X$ is a local minimum of $F$, we have by \Cref{cor:sw_local_min_necessary_cond} that
    \begin{equation}
        \frac{1}{N^2} \sum_{i < j} \frac{1}{\|X_i-X_j\|} \leq \frac{\alpha}{2} \frac{\cH^{d-1}(\bS^{d-1})}{\cH^{d-2}(\bS^{d-2})}.
    \end{equation}
    Combining these inequalities, we deduce
    \begin{equation} \label{eq:bound_N_for_aligned_local_minima}
        \log(N) \leq 2\alpha Rd \frac{\cH^{d-1}(\bS^{d-1})}{\cH^{d-2}(\bS^{d-2})}.
    \end{equation}
    This finishes the proof.
\end{proof}

Let us discuss more in detail the bound \eqref{eq:bound_N_for_aligned_local_minima}, which gives an upper bound of the $N > 0$ for which $F$ can admit local minima consisting of aligned points. 
For every $k > 0$, we know that the area of the unit sphere $\bS^{k-1}$ is given by $\cH^{k-1}(\bS^{k-1}) = \frac{2\pi^{k/2}}{\Gamma(k/2)}$, where $\Gamma$ is the Gamma function. Using the Stirling formula $\Gamma(x) \sim \sqrt{2\pi} x^{x-1/2}e^{-x}$ as $x \to +\infty$, one can then check that
\begin{equation}
    \frac{\cH^{d-1}(\bS^{d-1})}{\cH^{d-2}(\bS^{d-2})} \sim \sqrt{\frac{2\pi}{d}}, \quad d \to +\infty.
\end{equation}

Thus, for large $d$, 
\eqref{eq:bound_N_for_aligned_local_minima} rewrites approximately as
\begin{equation}
    N \lesssim e^{2\alpha R\sqrt{2\pi d}}
\end{equation}

For small dimensions, we give in the following table the approximate values of $d\frac{\cH^{d-1}(\bS^{d-1})}{\cH^{d-2}(\bS^{d-2})}$ for $d$ from $2$ to $10$:
\begin{center}
    \begin{tabular}{|c|c|}
         $d$ &  $d\cH^{d-1}(\bS^{d-1})/\cH^{d-2}(\bS^{d-2})$ \\
         \hline
        2 & 6.28 \\
        3 & 6.00 \\
        4 & 6.28 \\
        5 & 6.67 \\
        6 & 7.07 \\
        7 & 7.47 \\
        8 & 7.85 \\
        9 & 8.23 \\
        10 & 8.59 
    \end{tabular}
\end{center}

\subsection{Weak limits of local minima} \label{subsec:limits_local_min}

In this section, we consider the following question: assume that, for every $N > 0$, we have a point cloud $X^N \in (\R^d)^N$ which is a local minimum of the semi-discrete Sliced-Wasserstein functional $F_N : X \in (\R^d)^N \mapsto \frac 12 \SW_2^2(\mu_X,\rho)$, denote $\mu_N := \mu_{X^N}$ the empirical measure of the $X^N$, and assume that the sequence $(\mu_N)_N$ converges weakly towards some measure $\mu \in \cP(\R^d)$. We want to investigate what properties are satisfied by $\mu$. Using the previous non-concentration results on local minima of the semi-discretized problem, we have the following proposition:

\begin{proposition} \label{prop:limit_of_local_min_nonconcentration}
    Assume that $\rho$ satisfies \Cref{assumption:bounded_proj_densities} with $\alpha > 0$. Then:
    \begin{enumerate}
        \item \label{item:limit_loc_min:atomless} $\mu$ is atomless.
        \item \label{item:limit_loc_min:finite_riesz_energy} $\mu$ has finite Riesz energy
        \begin{equation}
            I_1(\mu) := \iint \frac{1}{\|x-y\|} \dd\mu(x)\dd\mu(y) \leq \alpha \frac{\cH^{d-1}(\bS^{d-1})}{\cH^{d-2}(\bS^{d-2})} < +\infty 
        \end{equation}
        \item \label{item:limit_loc_min:frostman_cond} For every open ball $\mathring{B}(x,r)$ with $x \in \R^d$ and $r > 0$, $\mu$ satisfies the Frostman bound
        \begin{equation}
            \mu(\mathring{B}(x,r)) \leq 2 \frac{\cH^{d-1}(\bS^{d-1})}{\cH^{d-2}(\bS^{d-2})} \alpha r.
        \end{equation}
    \end{enumerate}
\end{proposition}

\begin{proof}
    Point \ref{item:limit_loc_min:atomless} is an immediate consequence of either points \ref{item:limit_loc_min:finite_riesz_energy} or \ref{item:limit_loc_min:frostman_cond}. Fix an open ball $\mathring{B}(x,r)$ of $\R^d$, then, for every $N > 0$, by \Cref{cor:local_min_frostman_bound}, we have 
    \begin{equation}
        \mu_N(\mathring{B}(x,r)) \leq 2 \frac{\cH^{d-1}(\bS^{d-1})}{\cH^{d-2}(\bS^{d-2})} \alpha r + \frac{1}{N}.
    \end{equation}
    Since $\mathring{B}(x,r)$ is open, we have by property of weak limits (see \citet[Equation 5.1.16]{ambrosio2005gradient}) that
    \begin{equation}
        \mu(\mathring{B}(x,r)) \leq \liminf_{N \to +\infty} \mu_N(\mathring{B}(x,r)) \leq \lim_{N \to +\infty} 2 \frac{\cH^{d-1}(\bS^{d-1})}{\cH^{d-2}(\bS^{d-2})} \alpha r + \frac{1}{N} = 2 \frac{\cH^{d-1}(\bS^{d-1})}{\cH^{d-2}(\bS^{d-2})} \alpha r.
    \end{equation}
    This proves point \ref{item:limit_loc_min:frostman_cond}. Now, fix $M > 0$, and consider the function $K_M : (x,y) \in (\R^d)^2 \mapsto \min(M,1/\|x-y\|)$. This is a continuous and bounded function. Moreover, since $\mu_N$ converges weakly to $\mu$, the product measures $\mu_N \otimes \mu_N$ converge weakly to $\mu \otimes \mu$. Thus, we have
    \begin{align}
        \iint K_M(x,y) \dd\mu(x)\dd\mu(y) &= \lim_{N \to +\infty} \iint K_M(x,y) \dd\mu_N(x)\dd\mu_N(y) \\
        &= \lim_{N \to +\infty} \frac{M}{N} + \frac{1}{N^2} \sum_{i \neq j} \min\left(M, \frac{1}{\|X_i^N-X_j^N\|}\right) \\
        &\leq \liminf_{N \to +\infty} \frac{1}{N^2} \sum_{i \neq j} \frac{1}{\|X_i^N-X_j^N\|} \\
        &\leq \alpha \frac{\cH^{d-1}(\bS^{d-1})}{\cH^{d-2}(\bS^{d-2})}
    \end{align}
    where we used in the first line the fact that $X^N \notin \Delta_N$ for every $N > 0$ by \Cref{prop:no_local_min_on_diagonal}, and we used \Cref{cor:sw_local_min_necessary_cond} in the last line. Letting $M \to +\infty$, we deduce by monotone convergence that 
    \begin{equation}
        I_1(\mu) = \iint \frac{1}{\|x-y\|} \dd\mu(x)\dd\mu(y) \leq \alpha \frac{\cH^{d-1}(\bS^{d-1})}{\cH^{d-2}(\bS^{d-2})}.
    \end{equation}
    This proves point \ref{item:limit_loc_min:finite_riesz_energy}.
\end{proof}

\begin{corollary} \label{cor:limit_of_local_min_no_h1_mass}
    Under the assumptions of \Cref{prop:limit_of_local_min_nonconcentration}, for every set $A \subseteq \R^d$ such that $\cH^1(A) < +\infty$, we have $\mu(A) = 0$.
\end{corollary}

\begin{proof}
    Let $A \subseteq \R^d$ be such that $\cH^1(A) < +\infty$. Assume by contradiction that $\mu(A) > 0$. Then there exists a compact set $K \subseteq A$ such that $\mu(K) > 0$. Since $\cH^1(K) \leq \cH^1(A) < +\infty$, by \citep[Theorem 8.7(1)]{mattila1995geometry}, we have $C_1(K) = 0$, where $C_1(K)$ is the Riesz $1$-capacity of $K$, defined as the supremum of the $I_1(\nu)^{-1}$ where $\nu \in \cP(\R^d)$ has compact support with $\spt \nu \subseteq K$ \citep[Definition 8.4]{mattila1995geometry}. But let $\nu := \mu_{|K}/\mu(K) \in \cP(\R^d)$. We then have
    \begin{equation}
        I_1(\nu) = \frac{1}{\mu(K)^2} \iint_{K \times K} \frac{1}{\|x-y\|} \dd\mu(x) \dd\mu(y) \leq \frac{1}{\mu(K)^2} I_1(\mu),
    \end{equation}
    so $I_1(\nu) < +\infty$ by \Cref{prop:limit_of_local_min_nonconcentration}, so that $I_1(\nu)^{-1} > 0$. Yet $\nu$ is compactly supported, with $\spt \nu \subseteq K$, so this implies $C_1(K) > 0$, which contradicts $C_1(K) = 0$. This finishes the proof.
\end{proof}

\bibliography{biblio}

\end{document}

%% file: macros.tex
\newcommand{\eps}{\epsilon}
\newcommand{\veps}{\varepsilon}

\newcommand{\N}{\mathbb{N}}
\newcommand{\R}{\mathbb{R}}
\newcommand{\bS}{\mathbb{S}}

\newcommand{\cC}{\mathcal{C}}
\newcommand{\cD}{\mathcal{D}}

\newcommand{\cH}{\mathcal{H}}
\newcommand{\cL}{\mathcal{L}}

\newcommand{\cP}{\mathcal{P}}
\newcommand{\cS}{\mathcal{S}}

\newcommand{\frkS}{\mathfrak{S}}

\newcommand{\dd}{\ \mathrm{d}}
\newcommand{\sgn}{\mathrm{sgn}}
\newcommand{\Int}{\mathrm{Int}}

\newcommand{\Id}{\mathop{\mathrm{Id}}\nolimits}

\newcommand{\W}{\mathop{\mathrm{W}}\nolimits}
\newcommand{\SW}{\mathop{\mathrm{SW}}\nolimits}

\newcommand{\Ran}{\R_{\mathrm{an}}}
\newcommand{\Ranexp}{\R_{\mathrm{an},\mathrm{exp}}}

\DeclareMathOperator*{\Tr}{Tr}
\DeclareMathOperator*{\dist}{dist}
\DeclareMathOperator*{\spt}{spt}

\newcommand{\sca}[2]{\left\langle#1\middle|#2\right\rangle}

\newcommand{\setcond}{\;|\;}